\documentclass[a4paper,11pt]{amsart}
\usepackage[width=164mm,top=25mm,bottom=25mm,headheight=14pt,headsep=7mm]{geometry}
\usepackage{amssymb}
\usepackage{iftex}
\ifPDFTeX
  \usepackage[T1]{fontenc}
\fi
\usepackage{newtxtext}
\usepackage{newtxmath}
\usepackage{microtype}
\usepackage{booktabs}
\usepackage{proof}
\usepackage{url}
\usepackage{tikz}
\usetikzlibrary{arrows.meta,positioning}
\usepackage[unicode,hidelinks]{hyperref}
\usepackage{bookmark}
\hypersetup{
  pdftitle={Prelinearity and Russell's Paradox: The Inconsistency of Cantor--\L{}ukasiewicz Set Theory},
  pdfauthor={Takahiro Sanada},
  pdflang={en}
}
\makeatletter
\renewcommand{\paragraph}{\@startsection{paragraph}{4}{\z@}%
  {.45\baselineskip plus .15\baselineskip minus .1\baselineskip}%
  {-.6em}{\normalfont\bfseries\itshape}}
\makeatother

\theoremstyle{plain}
\newtheorem{theorem}{Theorem}[section]
\newtheorem{proposition}[theorem]{Proposition}
\newtheorem{lemma}[theorem]{Lemma}
\newtheorem{corollary}[theorem]{Corollary}

\theoremstyle{definition}
\newtheorem{definition}[theorem]{Definition}

\theoremstyle{remark}
\newtheorem{remark}[theorem]{Remark}

\newcommand{\FLew}{\mathbf{FLew}}
\newcommand{\Luk}{\textbf{\L}}
\newcommand{\MTL}{\mathbf{MTL}}
\newcommand{\BL}{\mathbf{BL}}
\newcommand{\FLewset}{\FLew_{\mathrm{set}}}
\newcommand{\MTLset}{\MTL_{\mathrm{set}}}
\newcommand{\Lset}{\Luk_{\mathrm{set}}}
\newcommand{\suc}{\sigma}
\newcommand{\sCl}{\suc\mathrm{Cl}}
\newcommand{\sInv}{\suc\mathrm{Inv}}
\newcommand{\russel}{\mathbf{r}}
\newcommand{\moh}{\mathbf{m}}
\newcommand{\diag}{\mathbf{d}}
\newcommand{\quadr}{\mathbf{q}}

\newcommand{\condmem}[2]{#1\in_{\ast}#2}
\newcommand{\mult}[2]{[#1]_{#2}}

\tikzset{proof diagram/.style={
  statement/.style={draw=black!75, line width=.55pt, rounded corners=1.5pt,
    align=center, minimum width=70mm, minimum height=15mm, inner sep=5pt},
  branch/.style={statement, minimum width=48mm},
  proof arrow/.style={-{Stealth[length=5pt,width=4pt]}, line width=.65pt,
    draw=black!80, shorten <=1.5pt, shorten >=1.5pt},
  reason/.style={font=\small, align=center, inner sep=2pt}
}}

\title[Prelinearity and Russell's Paradox]{Prelinearity and Russell's Paradox:\\
  The Inconsistency of Cantor--\L{}ukasiewicz Set Theory}
\author{Takahiro Sanada}
\address{Fukui Prefectural University, Eiheiji, Japan}
\email{\href{mailto:tsanada@g.fpu.ac.jp}{tsanada@g.fpu.ac.jp}}

\begin{document}

\begin{abstract}
We prove that $\MTLset$, the naive set theory obtained by adding rules for
universal quantification and unrestricted comprehension to monoidal t-norm
logic $\MTL$, is inconsistent. As a corollary, we answer the
consistency question for Cantor--\L{}ukasiewicz set theory in the negative.
The key observation is that prelinearity can partially substitute for
contraction. More precisely, if $B$ is derivable from finitely many copies of
$\neg A\to A$, then $B$ is derivable from two copies of $A$. We use this
observation to reconstruct Russell's paradox and derive a contradiction
without contraction.
\end{abstract}

\maketitle

\section{Introduction}

Where does the usual derivation of Russell's paradox from unrestricted
comprehension use contraction? Let $0$ denote falsity and write
$\neg A:=A\to 0$. For Russell's set $\russel:=\{x\mid\neg(x\in x)\}$, write
$R:=\russel\in\russel$ for the assertion that $\russel$ belongs to itself.
Comprehension gives both $R\Rightarrow\neg R$ and $\neg R\Rightarrow R$.
We use $R$ once to derive $\neg R$ and a second time to derive a contradiction.
It is contraction that reduces these two copies of $R$ to one.
\[
  \infer[\text{contraction}]{R\Rightarrow 0}{
    \infer[\mathrm{cut}]{R,R\Rightarrow 0}{
      R\Rightarrow\neg R & \neg R,R\Rightarrow 0
    }
  }
\]
Applying the right rule for implication to $R\Rightarrow 0$ gives
$\Rightarrow\neg R$. Cutting this with $\neg R\Rightarrow R$ gives
$\Rightarrow R$, and a final cut with $R\Rightarrow 0$ yields $\Rightarrow 0$.

Can we consistently admit unrestricted comprehension if we drop contraction?
Consider $\FLew$, the Full Lambek calculus with exchange and weakening
but without contraction. By a cut elimination result of Grišin~\cite{Grisin1982},
the set theory obtained by adding rules for universal quantification and
unrestricted comprehension to $\FLew$ is consistent
\cite[Theorem~23]{Terui2026}.
How far can we strengthen the underlying logic while preserving consistency?
Adding prelinearity $(A\to B)\vee(B\to A)$ to $\FLew$ yields
monoidal t-norm logic $\MTL$, introduced by Esteva and Godo~\cite{EG2001}.
Adding divisibility to $\MTL$ yields basic fuzzy logic $\BL$.
Adding double negation elimination to $\BL$ in turn yields
infinite-valued \L{}ukasiewicz logic $\Luk$.

In 1954, Moh Shaw-Kwei~\cite{Moh1954} used iterated implication to
generalize Curry's paradox~\cite{Curry1942}. We call the rule that reduces
$n+1$ copies of an assumption to $n$ copies the \emph{rule of absorption of
order~$n$}. The contraction used above is the case $n=1$. Moh showed that
unrestricted comprehension leads to a contradiction if we admit absorption
of order~$n$ for some positive integer $n$. In $m$-valued \L{}ukasiewicz
logic ($m\geq 2$), absorption of order $m-1$ holds. In infinite-valued
\L{}ukasiewicz logic, absorption fails at every finite order.

In 1957, Skolem~\cite{Skolem1957} conjectured that unrestricted comprehension
is consistent over infinite-valued \L{}ukasiewicz logic~\cite{BH2015}.
Working in formulations without abstraction terms, Skolem,
Chang~\cite{Chang1963}, and Fenstad~\cite{Fenstad1964} each proved consistency
under different restrictions on the defining formulas in the comprehension
axioms. In 1979, White~\cite{White1979} published a proof of the consistency
of unrestricted comprehension. Terui~\cite{Terui2014} later identified a gap
in the argument. In their 2011 survey, Běhounek, Cintula, and Hájek~\cite{BCH2011}
explicitly noted that the consistency of Cantor--\L{}ukasiewicz set theory
was still open. Hájek~\cite{Hajek2013} also discussed this question.

In 2005, Hájek~\cite{Hajek2005} proved that adding mathematical induction
on the set $\omega$ of natural numbers to Cantor--\L{}ukasiewicz set theory
yields a contradiction. In 2009, Yatabe~\cite{Yatabe2009} gave a short
alternative proof of this theorem by generalizing Moh's argument.

Běhounek and Haniková~\cite{BH2015} studied the theory
$\mathrm{C}_{\MTL}$ obtained by adding unrestricted comprehension
as an axiom schema to first-order $\MTL$. They showed that adding
the axiom of extensionality leads to a contradiction. They also derived
a contradiction upon adding the axiom $A^n\to A^{n+1}$ for any fixed
positive integer $n$. This axiom corresponds to absorption of order~$n$.

Following Terui~\cite{Terui2026}, we use the name
\emph{Cantor--\L{}ukasiewicz set theory}, denoted by $\Lset$, for the
extension of $\Luk$ by rules for universal quantification and
unrestricted comprehension.
In 2026, Terui used the Brouwer fixed point theorem to prove the consistency
of a fragment $\Lset^{-}$ in which the instantiating term in the left rule
for universal quantification $(\forall\mathrm{L})$ must be a variable
or a closed term~\cite{Terui2026}. This restriction still allows us to form
abstraction terms with free variables. Does consistency persist if we also
allow instantiation with such terms in $(\forall\mathrm{L})$?

We answer this question in the negative. Adding prelinearity alone to naive
set theory over $\FLew$ suffices to derive a contradiction.
We do not assume mathematical induction, the axiom of extensionality,
or any rule of absorption of finite order. We write $\MTLset$ for the extension
of $\MTL$ by rules for universal quantification and unrestricted
comprehension.

\medskip
\noindent\textbf{Main theorem (Theorem~\ref{thm:contradiction}).}\quad
\emph{The theory $\MTLset$ is inconsistent. That is, $\Rightarrow 0$ is
derivable in $\MTLset$.}
\medskip

\begin{samepage}
\begin{corollary}\label{cor:luk-set}
  Cantor--\L{}ukasiewicz set theory $\Lset$ is inconsistent.
\end{corollary}
\begin{proof}
  The logic $\Luk$ extends $\MTL$, and the two set theories
  have the same rules for universal quantification and membership.
  Thus the derivation of $\Rightarrow 0$ in $\MTLset$ is also a derivation
  in $\Lset$.
\end{proof}
\end{samepage}

Table~\ref{tab:consistency} summarizes how consistency depends on the
underlying logic and the terms allowed in $(\forall\mathrm{L})$.
When only variables and closed terms are allowed, consistency over
$\MTLset$ follows from the consistency of $\Lset^{-}$.
\begin{table}[!htbp]
  \centering
  \caption{Consistency by underlying logic and choice of instantiating term
    in $(\forall\mathrm{L})$}
  \label{tab:consistency}
  \begin{tabular}{@{}lll@{}}
    \toprule
    Logic & Variables and closed terms only & Arbitrary terms \\
    \midrule
    $\FLewset$ & Consistent & Consistent~\cite{Grisin1982} \\
    $\MTLset$ & Consistent & Inconsistent (Theorem~\ref{thm:contradiction}) \\
    $\Lset$ & Consistent~\cite{Terui2026} & Inconsistent (Corollary~\ref{cor:luk-set}) \\
    \bottomrule
  \end{tabular}
\end{table}

The key observation is that prelinearity can partially substitute for
contraction. Put $H(A):=\neg A\to A$ and write $X\Vdash Y$ if $Y$ is
derivable from finitely many copies of $X$. After defining $\MTLset$ in
Section~\ref{sec:mtl-set}, we use prelinearity in Section~\ref{sec:contraction}
to compare $A$ with $\neg A$ and establish the following implication
(Proposition~\ref{prop:contraction}).
\[
  H(A)\Vdash B \quad\Longrightarrow\quad A,A\Rightarrow B
\]
The crucial point is that exactly two copies of $A$ remain on the left.
Indeed, if $H(A)\Vdash 0$, then applying the right rule for implication
twice to $A,A\Rightarrow 0$ gives $\Rightarrow A\to(A\to 0)$.
When $A$ is the self-membership formula $v\in v$, this iterated implication
is the defining condition for Moh's set in the case $n=2$.

Section~\ref{subsec:diagonal-conditions} isolates three conditions under
which prelinearity can take the place of absorption of order~$2$ in Moh's
argument and explains why we introduce a parameter.
In Section~\ref{sec:diagonal} we assume the three conditions in their
parameterized form and construct a diagonal set to derive a contradiction.
Finally, in Section~\ref{sec:inv-construction} we construct a formula
satisfying the three conditions. The proofs of Lemma~\ref{lem:diag-self}
and Proposition~\ref{prop:inv-shift} instantiate the left rule for universal
quantification with abstraction terms containing free variables. These
instances of the rule are unavailable in $\Lset^{-}$.

\paragraph{Use of AI}
I used generative AI (GPT-6.3 Astra) to discover the proof of the main theorem.
I checked the proof and recast it in terms of prelinearity as a partial
substitute for contraction. Drawing on the connections with Russell's and
Moh's paradoxes, I clarified the conditions needed for diagonalization
and the role of the parameter. I also organized the main concepts,
divided the argument into lemmas, and introduced the terminology and notation.
I used generative AI in drafting and revising the manuscript as well.
I take full responsibility for the contents of this paper.

\section{Definition of \texorpdfstring{$\MTLset$}{MTL-set}}
\label{sec:mtl-set}

We present monoidal t-norm logic $\MTL$ by adding the axiom of
prelinearity to the sequent calculus $\FLew$, which has exchange
and both left and right weakening. We obtain $\MTLset$ by extending
$\MTL$ to the language of sets and adding rules for universal
quantification and unrestricted comprehension.

\subsection{Language}

Fix a countably infinite set of variables $x,y,z,\ldots$. We define terms
$t,u$ and formulas $A,B$ by mutual induction according to the grammar
\[
  \begin{aligned}
    t,u &::= x \mid \{x \mid A\},\\
    A,B &::= t \in u \mid 0 \mid 1
      \mid (A \cdot B) \mid (A \wedge B) \mid (A \vee B)
      \mid (A \to B) \mid \forall x\,A .
  \end{aligned}
\]
Membership $\in$ is the only predicate symbol. We include neither equality
nor the axiom of extensionality. The body $A$ of an abstraction term
$\{x \mid A\}$ may be any formula, including one with free variables other than $x$.

Both $\{x \mid A\}$ and $\forall x\,A$ bind $x$ in $A$. We identify terms
and formulas up to renaming of bound variables. We write $A[t/x]$ for
the result of replacing all free occurrences of $x$ in $A$ by $t$,
avoiding variable capture. We use the abbreviations
\[
  \neg A := A \to 0, \qquad
  A \leftrightarrow B := (A \to B) \wedge (B \to A).
\]

\subsection{Sequents and inference rules}

We write sequents as $\Gamma \Rightarrow \Pi$. The left-hand side $\Gamma$
is a finite, possibly empty sequence of formulas. We write $\Gamma,\Delta$
for the concatenation of $\Gamma$ and $\Delta$. The right-hand side
$\Pi$ is either empty or a single formula. An empty right-hand side is
syntactically distinct from one consisting of the formula $0$.

\paragraph{Identity, cut, exchange, and weakening.}
\[
  \infer[(\mathrm{id})]{A \Rightarrow A}{}
  \qquad
  \infer[(\mathrm{cut})]{\Gamma,\Delta \Rightarrow \Pi}
    {\Gamma \Rightarrow A & A,\Delta \Rightarrow \Pi}
  \qquad
  \infer[(\mathrm{ex})]{\Delta \Rightarrow \Pi}{\Gamma \Rightarrow \Pi}
\]
\[
  \infer[(\mathrm{WL})]{\Gamma,\Delta \Rightarrow \Pi}{\Delta \Rightarrow \Pi}
  \qquad
  \infer[(\mathrm{WR})]{\Gamma \Rightarrow B}{\Gamma \Rightarrow}
\]
In the exchange rule $(\mathrm{ex})$, $\Delta$ is any permutation of $\Gamma$.
We count repeated occurrences of the same formula on the left separately.
There is no contraction rule.

\paragraph{Constants.}
\[
  \infer[(0\mathrm{L})]{0 \Rightarrow}{}
  \quad
  \infer[(0\mathrm{R})]{\Gamma \Rightarrow 0}{\Gamma \Rightarrow}
  \quad
  \infer[(1\mathrm{L})]{1,\Gamma \Rightarrow \Pi}{\Gamma \Rightarrow \Pi}
  \quad
  \infer[(1\mathrm{R})]{\Rightarrow 1}{}
\]

\paragraph{Multiplicative conjunction and implication.}
\[
  \infer[(\cdot\mathrm{L})]{A \cdot B,\Gamma \Rightarrow \Pi}
    {A,B,\Gamma \Rightarrow \Pi}
  \qquad
  \infer[(\cdot\mathrm{R})]{\Gamma,\Delta \Rightarrow A \cdot B}
    {\Gamma \Rightarrow A & \Delta \Rightarrow B}
\]
\[
  \infer[(\mathord{\to}\mathrm{L})]{A \to B,\Gamma,\Delta \Rightarrow \Pi}
    {\Gamma \Rightarrow A & B,\Delta \Rightarrow \Pi}
  \qquad
  \infer[(\mathord{\to}\mathrm{R})]{\Gamma \Rightarrow A \to B}
    {A,\Gamma \Rightarrow B}
\]

\paragraph{Additive conjunction and disjunction.}
Here $i$ is either $1$ or $2$.
\[
  \infer[(\wedge\mathrm{L}_i)]{A_1 \wedge A_2,\Gamma \Rightarrow \Pi}
    {A_i,\Gamma \Rightarrow \Pi}
  \qquad
  \infer[(\wedge\mathrm{R})]{\Gamma \Rightarrow A \wedge B}
    {\Gamma \Rightarrow A & \Gamma \Rightarrow B}
\]
\[
  \infer[(\vee\mathrm{L})]{A \vee B,\Gamma \Rightarrow \Pi}
    {A,\Gamma \Rightarrow \Pi & B,\Gamma \Rightarrow \Pi}
  \qquad
  \infer[(\vee\mathrm{R}_i)]{\Gamma \Rightarrow A_1 \vee A_2}
    {\Gamma \Rightarrow A_i}
\]
The rules $(\cdot\mathrm{R})$ and $(\mathord{\to}\mathrm{L})$ concatenate
the two contexts $\Gamma$ and $\Delta$. The rules $(\wedge\mathrm{R})$
and $(\vee\mathrm{L})$ use the same context $\Gamma$ in both premises.

\paragraph{Prelinearity.}
We take the following sequent as an axiom for all formulas $A,B$,
including those with free variables.
\[
  \infer[(\mathrm{PL})]{\Rightarrow (A \to B) \vee (B \to A)}{}
\]

\paragraph{Universal quantification.}
\[
  \infer[(\forall\mathrm{L})]{\forall x\,A,\Gamma \Rightarrow \Pi}
    {A[t/x],\Gamma \Rightarrow \Pi}
  \qquad
  \infer[(\forall\mathrm{R})]{\Gamma \Rightarrow \forall x\,A}
    {\Gamma \Rightarrow A[y/x]}
\]
In $(\forall\mathrm{L})$, $t$ may be any term, including an abstraction
term with free variables. In $(\forall\mathrm{R})$, the eigenvariable $y$
must not occur free in any formula of $\Gamma$ or in $\forall x\,A$.

In Terui's system $\Lset^{-}$~\cite[Definition~30]{Terui2026}, the term $t$
in $(\forall\mathrm{L})$ must be either a variable or a closed term
(a term with no free variables).

\paragraph{Unrestricted comprehension.}
The following membership rules apply to every formula $A$ and every term $t$.
\[
  \infer[(\mathord{\in}\mathrm{L})]{t \in \{x \mid A\},\Gamma \Rightarrow \Pi}
    {A[t/x],\Gamma \Rightarrow \Pi}
  \qquad
  \infer[(\mathord{\in}\mathrm{R})]{\Gamma \Rightarrow t \in \{x \mid A\}}
    {\Gamma \Rightarrow A[t/x]}
\]
In particular, applying the left and right rules for membership separately to
the identity axiom $A[t/x] \Rightarrow A[t/x]$ gives the two sequents
\[
  t \in \{x \mid A\} \Rightarrow A[t/x],
  \qquad
  A[t/x] \Rightarrow t \in \{x \mid A\}.
\]

In the derivations below, we often omit applications of exchange,
for instance those needed to apply cut.

A derivation in $\MTLset$ is a finite tree whose leaves are axioms and
whose internal nodes are applications of the inference rules above.

\subsection{Notation}
\begin{itemize}
  \item We write $\mult{X}{n}$ for the sequence of $n$ copies of a formula $X$.
  In particular, $\mult{X}{0}$ is the empty sequence. For example,
  $\mult{X}{2} \Rightarrow Y$ stands for $X,X \Rightarrow Y$.
  \item We write $X \Vdash Y$ if $\mult{X}{n} \Rightarrow Y$ is derivable
  for some natural number $n$.
  \item For $n \geq 1$, let $X^n$ denote the product of $n$ copies of $X$
  under $\cdot$. We set $X^1=X$ and fix the bracketing of each product
  once and for all.
  \item We write $H(X) := \neg X \to X = (X \to 0) \to X$ and
  $L(X) := X \to \neg X = X \to (X \to 0)$.
  The letters $H$ and $L$ stand for \emph{High} and \emph{Low}, respectively.
\end{itemize}

\begin{remark}[Truth values of $H$ and $L$]\label{rem:hl-truth-values}
  In the standard semantics of \L{}ukasiewicz logic, if $v(A)=a$, then
  \[
    \begin{aligned}
      v(H(A))&=\min\{1,2a\},\\
      v(L(A))&=\min\{1,2(1-a)\}.
    \end{aligned}
  \]
  Hence
  \[
    \begin{aligned}
      v(H(A))=1 &\quad\Longleftrightarrow\quad v(A)\geq\tfrac12,\\
      v(L(A))=1 &\quad\Longleftrightarrow\quad v(A)\leq\tfrac12.
    \end{aligned}
  \]
  Thus $H(A)$ expresses that the truth value of $A$ is at least $\tfrac12$,
  and $L(A)$ that it is at most $\tfrac12$. In particular, when
  $v(A)=\tfrac12$, both $H(A)$ and $L(A)$ have truth value $1$.
\end{remark}

\section{Prelinearity as a partial substitute for contraction}
\label{sec:contraction}

With contraction, if we can derive $B$ from finitely many copies of $A$,
we can derive it from a single copy. In other words, $A\Vdash B$ implies
$A\Rightarrow B$. In $\MTLset$, which lacks contraction, prelinearity
gives us the following inference.
\[
  H(A)\Vdash B \quad\Longrightarrow\quad A,A\Rightarrow B.
\]
No matter how many copies of $H(A)$ the original derivation uses, two copies
of $A$ suffice to derive the same conclusion $B$. In this sense prelinearity
serves as a partial substitute for contraction.

\begin{figure}[!htbp]
  \centering
  \begin{tikzpicture}[proof diagram,
    application step/.style={branch, minimum width=65mm, minimum height=9mm},
    application result/.style={application step, minimum height=15mm}]
    \node[statement, minimum height=9mm] (pl)
      {\textbf{Prelinearity}\quad $\Rightarrow H(A)\vee L(A)$};
    \node[statement, below=9mm of pl] (main)
      {\textbf{Proposition~\ref{prop:contraction}}\\[2pt]
       $H(A)\Vdash B \quad\Longrightarrow\quad A,A\Rightarrow B$};
    \draw[proof arrow] (pl.south) --
      node[reason, left=2mm] {Case split by Lemma~\ref{lem:remove-copies}}
      node[reason, right=2mm] {$L(A),A,A\Rightarrow 0$} (main.north);

    \node[application step, below=10mm of main, xshift=-37mm] (zero)
      {$H(A)\Vdash 0 \quad\Longrightarrow\quad A,A\Rightarrow 0$};
    \node[application step, below=10mm of main, xshift=37mm] (power)
      {$A^2\Rightarrow H(A)^n$};
    \draw[proof arrow] ([xshift=-10mm]main.south) -- ([xshift=14mm]zero.north);
    \draw[proof arrow] ([xshift=10mm]main.south) -- ([xshift=-14mm]power.north);
    \node[reason] at ([yshift=5mm]zero.north) {$B=0$};
    \node[reason] at ([yshift=5mm]power.north) {$B=H(A)^n$};

    \node[application result, below=9mm of zero] (diag)
      {\textbf{Corollary~\ref{cor:low-from-H}}\\[2pt]
       If $H(A)\Vdash 0$, then $\Rightarrow L(A)$\\[2pt]
       \small Section~\ref{sec:diagonal}\quad Diagonalization};
    \node[application result, below=9mm of power] (inv)
      {\textbf{Proposition~\ref{prop:square}}\\[2pt]
       $H^m(A^2)\Rightarrow H(A)^n$\\[2pt]
       \small Section~\ref{sec:inv-construction}\quad Constructing $\sInv_v(p)$};
    \draw[proof arrow] (zero.south) --
      node[reason, right=2mm] {Apply $(\mathord{\to}\mathrm{R})$ twice} (diag.north);
    \draw[proof arrow] (power.south) --
      node[reason, right=2mm] {Lemma~\ref{lem:lift-H}} (inv.north);
  \end{tikzpicture}
  \caption{Two applications of prelinearity as a partial substitute for
    contraction ($m\geq 0$, $n\geq 1$)}
  \label{fig:contraction}
\end{figure}
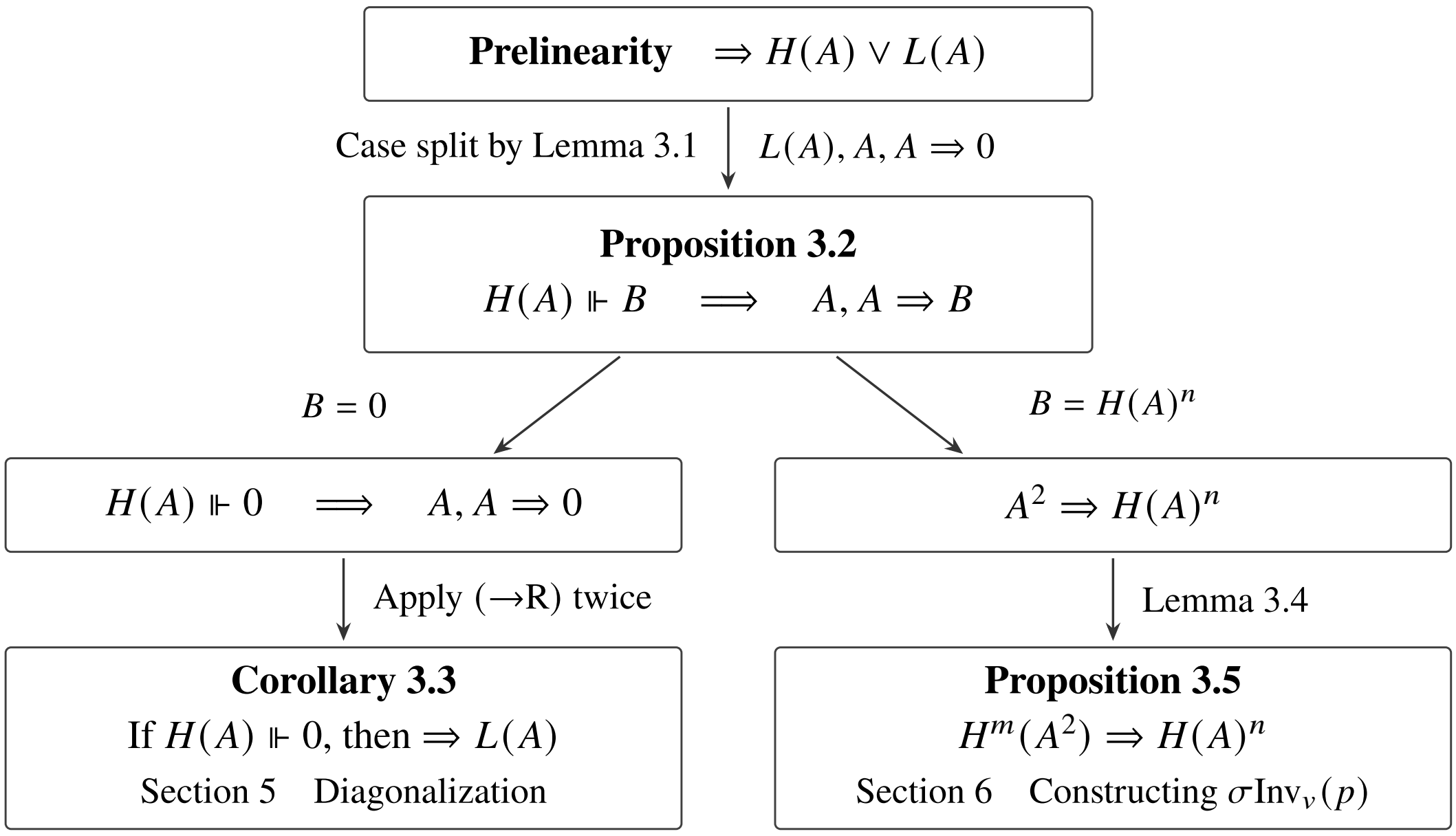

Figure~\ref{fig:contraction} shows two applications. In the diagonal argument
of Section~\ref{sec:diagonal}, we take $B=0$ and use the right rule for
implication to move both copies of $A$ to the right. In constructing the
formula for invariance in Section~\ref{sec:inv-construction}, we take
$B=H(A)^n$ to obtain as many copies of $H(A)$ as we need.
Throughout, we set $H^0(X):=X$ and $H^{m+1}(X):=H(H^m(X))$.

\subsection{Using prelinearity to replace assumptions}

Comparing $\neg A$ and $A$ by prelinearity gives
\[
  \Rightarrow \underbrace{(\neg A\to A)}_{H(A)}
          \vee \underbrace{(A\to\neg A)}_{L(A)}.
\]
In the $L(A)$ case, two copies of $A$ suffice to derive $0$.
In the $H(A)$ case, deriving $B$ may require several copies of $H(A)$.
We therefore repeat the case distinction until we have enough copies.

The next lemma corresponds to the principle of proof by cases in fuzzy
logic~\cite[Theorems~1.2.11 and~3.2.11(4)]{BCH2011}. We make the numbers
$n,m$ of copies used in the two cases explicit and keep the common
context $\Gamma$ unchanged.

\begin{lemma}\label{lem:remove-copies}
  For all natural numbers $n,m$, formulas $X,Y,Z$, and sequences
  $\Gamma$ of formulas, the following inference is derivable.
  \[
    \infer{\Gamma\Rightarrow Z}{
      \Rightarrow X\vee Y
      &
      \mult{X}{n},\Gamma\Rightarrow Z
      &
      \mult{Y}{m},\Gamma\Rightarrow Z
    }
  \]
\end{lemma}
\begin{proof}
  We proceed by induction on $n+m$. If $n=0$, the second premise is the
  conclusion. If $m=0$, the third premise is the conclusion.

  Assume $n,m\geq 1$. In the second premise, treat one copy of $X$ as
  part of the common context. In the third, add a copy of $X$ by left
  weakening and exchange. We can now apply the induction hypothesis (IH) to
  $n-1,m$ with common context $X,\Gamma$.
  \[
    \infer[\text{IH}]{X,\Gamma\Rightarrow Z}{
      \Rightarrow X\vee Y
      &
      \mult{X}{n-1},X,\Gamma\Rightarrow Z
      &
      \infer[\mathrm{ex}]{\mult{Y}{m},X,\Gamma\Rightarrow Z}{
        \infer[\mathrm{WL}]{X,\mult{Y}{m},\Gamma\Rightarrow Z}{
          \mult{Y}{m},\Gamma\Rightarrow Z
        }
      }
    }
  \]
  Similarly, applying the induction hypothesis to $n,m-1$ with common
  context $Y,\Gamma$ gives $Y,\Gamma\Rightarrow Z$. Since the left-hand
  side of $\Rightarrow X\vee Y$ is empty, only the common context
  $\Gamma$ remains on the left after the cut.
  \[
    \infer[\mathrm{cut}]{\Gamma\Rightarrow Z}{
      \Rightarrow X\vee Y
      &
      \infer[\vee\mathrm{L}]{X\vee Y,\Gamma\Rightarrow Z}{
        X,\Gamma\Rightarrow Z & Y,\Gamma\Rightarrow Z
      }
    }
    \qedhere
  \]
\end{proof}

Běhounek and Haniková~\cite[Section~4.5.3]{BH2015} generalized Russell's
set to $\russel_n:=\{x\mid(\neg(x\in x))^n\}$ for $n\geq 1$ and compared
the self-membership of $\russel_n$ and $\russel_{n+1}$. Write
$P:=\russel_n\in\russel_n$ and $Q:=\russel_{n+1}\in\russel_{n+1}$.
They first prove $(P\to Q)^n\to(Q\to P)$ and then use prelinearity
to infer $Q\to P$. This step corresponds to Lemma~\ref{lem:remove-copies}
with $X=P\to Q$, $Y=Z=Q\to P$, $m=1$, and $\Gamma$ empty.

\begin{proposition}[Prelinearity as a partial substitute for contraction]\label{prop:contraction}
  For all formulas $A,B$, we have
  \[
    H(A)\Vdash B \quad\Longrightarrow\quad A,A\Rightarrow B.
  \]
\end{proposition}
\begin{proof}
  Suppose that $\mult{H(A)}{n}\Rightarrow B$ is derivable for some natural
  number $n$. Left weakening and exchange give $\mult{H(A)}{n},A,A\Rightarrow B$.
  For the other case, we apply the left rule for implication to $L(A)$
  and derive $B$ as follows.
  \[
    \infer[\mathrm{cut}]{L(A),A,A\Rightarrow B}{
      \infer[\mathord{\to}\mathrm{L}]{L(A),A,A\Rightarrow 0}{
        \infer[\mathrm{id}]{A\Rightarrow A}{}
        &
        \infer[\mathord{\to}\mathrm{L}]{\neg A,A\Rightarrow 0}{
          \infer[\mathrm{id}]{A\Rightarrow A}{}
          &
          \infer[\mathrm{id}]{0\Rightarrow 0}{}
        }
      }
      &
      \infer[\mathrm{WR}]{0\Rightarrow B}{
        \infer[0\mathrm{L}]{0\Rightarrow}{}
      }
    }
  \]
  We now apply Lemma~\ref{lem:remove-copies} with the two copies of $A$
  as the common context.
  \[
    \infer[\text{Lemma~\ref{lem:remove-copies}}]{A,A\Rightarrow B}{
      \infer[\mathrm{PL}]{\Rightarrow H(A)\vee L(A)}{}
      &
      \mult{H(A)}{n},A,A\Rightarrow B
      &
      L(A),A,A\Rightarrow B
    }
    \qedhere
  \]
\end{proof}

\subsection{Two applications}

\paragraph{Discharging all assumptions for diagonalization.}
Take $B=0$ in Proposition~\ref{prop:contraction}. Exactly two copies of $A$
remain on the left, so applying the right rule for implication twice gives
$L(A)=A\to(A\to 0)$ on the right.

\begin{corollary}\label{cor:low-from-H}
  For any formula $A$, if $H(A)\Vdash 0$, then $\Rightarrow L(A)$ is derivable.
\end{corollary}
\begin{proof}
  For every natural number $n$, we have the following derivation.
  \[
    \infer[\mathord{\to}\mathrm{R}]{\Rightarrow L(A)}{
      \infer[\mathord{\to}\mathrm{R}]{A\Rightarrow\neg A}{
        \infer[\text{Proposition~\ref{prop:contraction}}]{A,A\Rightarrow 0}{
          \mult{H(A)}{n}\Rightarrow 0
        }
      }
    }
    \qedhere
  \]
\end{proof}
In Section~\ref{sec:diagonal}, once the left-hand side is empty, we can
apply the right rule for universal quantification to the variable that
occurred in the assumptions (Lemma~\ref{lem:HsInv--d-in-d}).

\paragraph{Deriving enough copies of $H(A)$ for invariance.}
Fix a positive integer $n$ and take $B=H(A)^n$ in
Proposition~\ref{prop:contraction}. Combining $n$ instances of the
identity axiom $H(A)\Rightarrow H(A)$ by $(\cdot\mathrm{R})$ gives
$\mult{H(A)}{n}\Rightarrow H(A)^n$. We obtain the following derivation.
\[
  \infer[\cdot\mathrm{L}]{A^2\Rightarrow H(A)^n}{
    \infer[\text{Proposition~\ref{prop:contraction}}]{A,A\Rightarrow H(A)^n}{
      \mult{H(A)}{n}\Rightarrow H(A)^n
    }
  }
\]
This derivation lets us replace $n$ copies of $H(A)$ on the left by a
single $A^2$ while preserving the other assumptions $\Gamma$.
We simply combine the $n$ copies of $H(A)$ by $(\cdot\mathrm{L})$ and cut.
\[
  \infer[\mathrm{cut}]{A^2,\Gamma\Rightarrow B}{
    A^2\Rightarrow H(A)^n
    &
    \infer[\cdot\mathrm{L}\times(n-1)]{H(A)^n,\Gamma\Rightarrow B}{
      \mult{H(A)}{n},\Gamma\Rightarrow B
    }
  }
\]
For example, taking $A=(t\in t)^2$ and $n=8$ in $A^2\Rightarrow H(A)^n$ gives
\[
  \bigl((t\in t)^2\bigr)^2\Rightarrow H((t\in t)^2)^8.
\]
We use this derivation in Section~\ref{sec:inv-construction} to prove
closure of the fourfold self-membership set under $\suc$.

\subsection{Extension to iterates of \texorpdfstring{$H$}{H}}

In Section~\ref{sec:inv-construction} we also need to derive $H(A)^n$
from the result of applying $H$ repeatedly to $A^2$. Applying $H$ to
both sides of $A^2\Rightarrow H(A)^n$, for instance, gives $H(H(A)^n)$
on the right. How can we keep $H(A)^n$ on the right? We first examine
what happens to the right-hand side and the remaining assumptions when
we apply $H$ to a single formula on the left.

\begin{lemma}\label{lem:lift-H}
  For all formulas $A,B$ and sequences $\Gamma$ of formulas, the following
  two inferences are derivable.
  \begin{gather}
    \infer{
      H(A), \Gamma, \Gamma \Rightarrow H(B)
    }{
      A, \Gamma \Rightarrow B
    }
    \label{eq:lift-H}\\
    \infer{
      H(A), \Gamma, \Gamma \Rightarrow 0
    }{
      A, \Gamma \Rightarrow 0
    }
    \label{eq:lift-zero}
  \end{gather}
\end{lemma}
\begin{proof}
  To apply $(\mathord{\to}\mathrm{L})$ to $H(A)=\neg A\to A$, we first
  derive $\neg B,\Gamma \Rightarrow \neg A$ in~\eqref{eq:lift-H}
  and $\Gamma \Rightarrow \neg A$ in~\eqref{eq:lift-zero}.
  \[
  \infer[\mathord{\to}\mathrm{R}]{H(A),\Gamma,\Gamma \Rightarrow H(B)}{
    \infer[\mathrm{ex}]{\neg B,H(A),\Gamma,\Gamma \Rightarrow B}{
      \infer[\mathord{\to}\mathrm{L}]{H(A),\neg B,\Gamma,\Gamma \Rightarrow B}{
        \infer[\mathord{\to}\mathrm{R}]{\neg B,\Gamma \Rightarrow \neg A}{
          \infer[\mathrm{ex}]{A,\neg B,\Gamma \Rightarrow 0}{
            \infer[\mathord{\to}\mathrm{L}]{\neg B,A,\Gamma \Rightarrow 0}{
              A,\Gamma \Rightarrow B
              &
              \infer[\mathrm{id}]{0 \Rightarrow 0}{}
            }
          }
        }
        &
        A,\Gamma \Rightarrow B
      }
    }
  }
  \qquad
  \infer[\mathord{\to}\mathrm{L}]{H(A),\Gamma,\Gamma \Rightarrow 0}{
    \infer[\mathord{\to}\mathrm{R}]{\Gamma \Rightarrow \neg A}{
      A,\Gamma \Rightarrow 0
    }
    &
    A,\Gamma \Rightarrow 0
  }
  \]
  In each case we use the derivation of the premise twice, so $\Gamma$
  occurs twice on the left of the conclusion.
\end{proof}

Recall the derivation of $L(A),A,A\Rightarrow 0$ in the proof of
Proposition~\ref{prop:contraction}. Combining the two copies of $A$ into
$A^2$ and applying~\eqref{eq:lift-zero} lets us apply $H$ to $A^2$
while keeping $0$ on the right. This requires two copies of $L(A)$,
but Lemma~\ref{lem:remove-copies} allows any finite number of copies.
We can therefore extend the argument as follows.

\begin{proposition}[Extension to iterates of $H$]\label{prop:square}
  For every natural number $m$ and all formulas $A,B$, we have
  \[
    H(A)\Vdash B \quad\Longrightarrow\quad H^m(A^2)\Rightarrow B.
  \]
  In particular, for every positive integer $n$, the sequent
  \[
    H^m(A^2)\Rightarrow H(A)^n
  \]
  is derivable.
\end{proposition}
\begin{proof}
  Assume $H(A)\Vdash B$ and choose a natural number $k$ such that
  $\mult{H(A)}{k}\Rightarrow B$ is derivable. Left weakening and
  exchange give $\mult{H(A)}{k},H^m(A^2)\Rightarrow B$.

  In the $L(A)$ case we apply~\eqref{eq:lift-zero} $m$ times.
  Each application doubles the number of copies of $L(A)$, so after
  $m$ applications we have $2^m$ copies.
  \[
    \infer[\mathrm{ex}]{\mult{L(A)}{2^m},H^m(A^2)\Rightarrow B}{
      \infer[\mathrm{cut}]{H^m(A^2),\mult{L(A)}{2^m}\Rightarrow B}{
        \infer[\eqref{eq:lift-zero}\times m]{H^m(A^2),\mult{L(A)}{2^m}\Rightarrow 0}{
          \infer[\cdot\mathrm{L}]{A^2,L(A)\Rightarrow 0}{
            \infer[\mathrm{ex}]{A,A,L(A)\Rightarrow 0}{
              L(A),A,A\Rightarrow 0
            }
          }
        }
        &
        \infer[\mathrm{WR}]{0\Rightarrow B}{
          \infer[0\mathrm{L}]{0\Rightarrow}{}
        }
      }
    }
  \]
  We now apply Lemma~\ref{lem:remove-copies} with $H^m(A^2)$ as the common context.
  \[
    \infer[\text{Lemma~\ref{lem:remove-copies}}]{H^m(A^2)\Rightarrow B}{
      \infer[\mathrm{PL}]{\Rightarrow H(A)\vee L(A)}{}
      &
      \mult{H(A)}{k},H^m(A^2)\Rightarrow B
      &
      \mult{L(A)}{2^m},H^m(A^2)\Rightarrow B
    }
  \]
  Finally, since $H(A)\Vdash H(A)^n$, taking $B=H(A)^n$ gives the second assertion.
\end{proof}

The number $m$ of iterations of $H$ determines the number $2^m$ of copies
of $L(A)$ used in the proof. We are free to choose the number $n$ of copies
of $H(A)$ independently of $m$. In Section~\ref{sec:inv-construction} we
exploit this freedom twice. We use $H^2(A^2)\Rightarrow H(A)^4$ to
transfer closure (Lemma~\ref{lem:inv-transfer}) and
$H^3(A^2)\Rightarrow H(A)$ to derive $H$-self-membership
(Lemma~\ref{lem:inv-plus}).

\section{Three conditions for diagonalization and the role of a parameter}
\label{subsec:diagonal-conditions}
We now explain how to choose the diagonal set used in Section~\ref{sec:diagonal}.

Recall Russell's argument from the introduction. Starting from $R,R\Rightarrow 0$,
we can apply the right rule for implication twice without using contraction.
This gives $\Rightarrow L(R)$. To derive self-membership by cutting
against $\neg R\Rightarrow R$, however, we would need $\Rightarrow\neg R$.
Let us therefore change the membership condition to match the form of $L(R)$.

\subsection{Moh Shaw-Kwei's paradox}
In the definition of Russell's set, replace $\neg(v\in v)$ by $L(v\in v)$.
This gives the set
\[
  \moh:=\{v\mid L(v\in v)\}=\{v\mid (v\in v)\to((v\in v)\to 0)\}.
\]
Write $C:=\moh\in\moh$ for its self-membership. The comprehension rules give
$C\Rightarrow L(C)$ and $L(C)\Rightarrow C$. We can derive $L(C)$ from
one copy of $C$ and then derive $0$ using two more copies of $C$.
If we can reduce these three copies of $C$ to two, applying the right rule
for implication twice gives $\Rightarrow L(C)$. This is an instance of
Moh Shaw-Kwei's paradox~\cite{Moh1954}.
\[
  \infer[\mathord{\in}\mathrm{R}]{\Rightarrow C}{
    \infer[\mathord{\to}\mathrm{R}\times 2]{\Rightarrow L(C)}{
      \infer[\text{absorption of order 2}]{C,C\Rightarrow 0}{
        \infer[\mathrm{cut}]{C,C,C\Rightarrow 0}{
          C\Rightarrow L(C) & L(C),C,C\Rightarrow 0
        }
      }
    }
  }
\]
Cutting the resulting sequent $\Rightarrow C$ twice against
$C,C\Rightarrow 0$ yields $\Rightarrow 0$.

More generally, define iterated implication by $A\to_0 B:=B$ and
$A\to_{n+1}B:=A\to(A\to_n B)$. The rule of absorption of order~$n$
allows us to infer $A\to_n B$ from $A\to_{n+1}B$~\cite[Section~3.2]{Libert2004}.
Rogerson and Restall~\cite[Section~4.1]{RR2004} reconstruct Moh's argument
by taking the implication corresponding to this rule as an axiom.
In our notation, the rule and Moh's set take the following form.
\[
  \infer[\text{absorption of order $n$}]{\mult{A}{n}\Rightarrow B}{
    \mult{A}{n+1}\Rightarrow B
  }
  \qquad
  \moh_n:=\{v\mid (v\in v)\to_n B\}
  \qquad(n\geq 1).
\]
Here $v$ is a variable that does not occur free in $B$. Put $C_n:=\moh_n\in\moh_n$.
By comprehension, we obtain $\mult{C_n}{n+1}\Rightarrow B$.
Absorption of order~$n$ reduces the number of assumptions to $n$.
Applying the right rule for implication $n$ times gives $\Rightarrow C_n\to_n B$.
The right rule for membership then yields $\Rightarrow C_n$.
Cutting this sequent $n$ times against $\mult{C_n}{n}\Rightarrow B$ yields
$\Rightarrow B$. The case $n=1$ is the set-theoretic form of Curry's paradox.
In particular, when $B=0$, the set $\moh_1$ is Russell's set $\russel$,
and $\moh_2$ is the set $\moh$ defined above.

\subsection{Prelinearity as a substitute for absorption}
In infinite-valued \L{}ukasiewicz logic, the rule of absorption of order~$n$
fails for every positive integer $n$~\cite[p.~24]{Libert2004}.

What would allow us to apply Proposition~\ref{prop:contraction} at the point
where Moh's argument uses absorption of order~$2$? Suppose that $H(C)\Vdash C$.
Then $\mult{H(C)}{m}\Rightarrow C$ is derivable for some natural number $m$.
Cutting away the three copies of $C$ one at a time gives $H(C)\Vdash 0$.
\[
  \infer[\text{Proposition~\ref{prop:contraction}}]{C,C\Rightarrow 0}{
    \infer[\mathrm{cut}\times 3]{\mult{H(C)}{3m}\Rightarrow 0}{
      \mult{H(C)}{m}\Rightarrow C & C,C,C\Rightarrow 0
    }
  }
\]
Thus, under the assumption $H(C)\Vdash C$, prelinearity can serve in place
of absorption of order~$2$. To generalize this argument, we replace
the membership condition $L(v\in v)$ of $\moh$ by $L(I_v)$.
Condition~\ref{cond:obs-shift} below corresponds to $H(C)\Vdash C$.
Conditions~\ref{cond:obs-report} and~\ref{cond:obs-build} relate $I_v$
to self-membership $v\in v$ and imply their equivalence in classical logic.

\begin{proposition}[Diagonalization without a parameter]\label{prop:diagonal-without-parameter}
  Let $I_v$ be a formula satisfying the following three conditions in
  $\MTLset$ for every term $v$.
  \begin{enumerate}
    \item\label{cond:obs-report} $I_v \Rightarrow H(v\in v)$
    \item\label{cond:obs-shift} $H(I_v) \Vdash I_v$
    \item\label{cond:obs-build} $v\in v \Vdash I_v$
  \end{enumerate}
  Then we can derive $\Rightarrow 0$ in $\MTLset$ using the diagonal set
  $\diag:=\{v\mid L(I_v)\}$.
\end{proposition}
\begin{proof}
  Substituting $\diag$ itself for $v$ in $L(I_v)$ gives
  $L(I_{\diag})=I_{\diag}\to(I_{\diag}\to 0)$. Hence we can derive $0$
  from $\diag\in\diag$ and two copies of $I_{\diag}$.
  \[
    \infer[\mathord{\in}\mathrm{L}]{\diag\in\diag,\mult{I_{\diag}}{2}\Rightarrow 0}{
      \infer[\mathord{\to}\mathrm{L}]{L(I_{\diag}),\mult{I_{\diag}}{2}\Rightarrow 0}{
        \infer[\mathrm{id}]{I_{\diag}\Rightarrow I_{\diag}}{}
        &
        \infer[\mathord{\to}\mathrm{L}]{\neg I_{\diag},I_{\diag}\Rightarrow 0}{
          \infer[\mathrm{id}]{I_{\diag}\Rightarrow I_{\diag}}{}
          &
          \infer[\mathrm{id}]{0\Rightarrow 0}{}
        }
      }
    }
  \]

  \begin{samepage}
    Applying~\eqref{eq:lift-zero} of Lemma~\ref{lem:lift-H} replaces
    $\diag\in\diag$ by $H(\diag\in\diag)$ and doubles the number of copies
    of $I_{\diag}$ from two to four. A cut with Condition~\ref{cond:obs-report}
    leaves five copies of $I_{\diag}$ on the left.
    \[
      \infer[\mathrm{cut}]{\mult{I_{\diag}}{5}\Rightarrow 0}{
        \infer[\text{Condition~\ref{cond:obs-report}}]{I_{\diag}\Rightarrow H(\diag\in\diag)}{}
        &
        \infer[\eqref{eq:lift-zero}]{H(\diag\in\diag),\mult{I_{\diag}}{4}\Rightarrow 0}{
          \diag\in\diag,\mult{I_{\diag}}{2}\Rightarrow 0
        }
      }
    \]
  \end{samepage}

  We now replace the five copies of $I_{\diag}$ on the left of
  $\mult{I_{\diag}}{5}\Rightarrow 0$ in two different ways.
  First, by Condition~\ref{cond:obs-build}, the sequent
  $\mult{\diag\in\diag}{\ell}\Rightarrow I_{\diag}$ is derivable for some
  natural number $\ell$. Using it to cut away each of the five copies of
  $I_{\diag}$ gives $\diag\in\diag\Vdash 0$.
  \[
    \infer[\mathrm{cut}\times 5]{\mult{\diag\in\diag}{5\ell}\Rightarrow 0}{
      \infer[\text{Condition~\ref{cond:obs-build}}]{\mult{\diag\in\diag}{\ell}\Rightarrow I_{\diag}}{}
      &
      \mult{I_{\diag}}{5}\Rightarrow 0
    }
  \]

  Second, by Condition~\ref{cond:obs-shift}, the sequent
  $\mult{H(I_{\diag})}{m}\Rightarrow I_{\diag}$ is derivable for some natural
  number $m$. The same sequence of cuts now gives $H(I_{\diag})\Vdash 0$.
  Corollary~\ref{cor:low-from-H}, a consequence of prelinearity, then gives
  the membership condition $L(I_{\diag})$ of $\diag$ without assumptions.
  \[
    \infer[\mathord{\in}\mathrm{R}]{\Rightarrow\diag\in\diag}{
      \infer[\text{Corollary~\ref{cor:low-from-H}}]{\Rightarrow L(I_{\diag})}{
        \infer[\mathrm{cut}\times 5]{\mult{H(I_{\diag})}{5m}\Rightarrow 0}{
          \infer[\text{Condition~\ref{cond:obs-shift}}]{\mult{H(I_{\diag})}{m}\Rightarrow I_{\diag}}{}
          &
          \mult{I_{\diag}}{5}\Rightarrow 0
        }
      }
    }
  \]
  Using the resulting derivation of $\Rightarrow\diag\in\diag$, we cut away
  the $5\ell$ copies of $\diag\in\diag$ in the first derivation one at a time
  and obtain a contradiction.
  \[
    \infer[\mathrm{cut}\times 5\ell]{\Rightarrow 0}{
      \Rightarrow\diag\in\diag
      &
      \mult{\diag\in\diag}{5\ell}\Rightarrow 0
    }
    \qedhere
  \]
\end{proof}

\subsection{Condition~\ref{cond:obs-shift} and the introduction of a parameter}
If we take $I_v:=v\in v$, then the diagonal set $\diag$ coincides with Moh's
set $\moh$, and Conditions~\ref{cond:obs-report} and~\ref{cond:obs-build} hold.
The difficulty lies in Condition~\ref{cond:obs-shift}, which requires us
to derive $I_v$ from finitely many copies of $H(I_v)$.

\begin{proposition}\label{prop:no-propositional-invariant}
  Treat $v\in v$ as a single atomic proposition. No formula $I_v$ built from
  $v\in v$ and the constants $0,1$ using only propositional connectives satisfies
  all three of the following conditions in propositional $\MTL$.
  \[
    I_v\Rightarrow H(v\in v),\qquad H(I_v)\Vdash I_v,\qquad v\in v\Vdash I_v.
  \]
\end{proposition}
\begin{proof}
  Suppose there is such a formula $I_v$ and fix it.
  In the standard semantics of \L{}ukasiewicz logic, write $i(a)$ for the
  truth value of $I_v$ when $v\in v$ is assigned the value $a\in[0,1]$.
  Each propositional connective has a continuous truth function, so
  $i\colon[0,1]\to[0,1]$ is continuous as well~\cite[Figure~3 and Theorem~12]{Terui2026}.

  By the soundness of $\MTL$, Condition~\ref{cond:obs-report} and
  Remark~\ref{rem:hl-truth-values} give $i(a)\leq\min\{1,2a\}$ for all
  $a\in[0,1]$. In particular, $i(0)=0$. By Condition~\ref{cond:obs-build},
  $\mult{v\in v}{\ell}\Rightarrow I_v$ is derivable for some natural number $\ell$.
  At $a=1$, the left-hand side has value $1$ regardless of the number of copies
  of $v\in v$, so $i(1)=1$.

  By the intermediate value theorem, $i(a)=\tfrac12$ for some $a\in(0,1)$.
  At this value of $a$, $H(I_v)$ has truth value $1$ by
  Remark~\ref{rem:hl-truth-values}. Yet Condition~\ref{cond:obs-shift} says that
  $\mult{H(I_v)}{m}\Rightarrow I_v$ is derivable for some natural number $m$.
  Since any product of copies of $1$ under $\cdot$ has value $1$, we obtain
  $i(a)=1$, a contradiction.
\end{proof}

Even with quantification and comprehension, the three conditions cannot
all be proved in Terui's system $\Lset^{-}$. Indeed, the derivation of a
contradiction from the three conditions in Proposition~\ref{prop:diagonal-without-parameter}
never uses the left rule for universal quantification. Proving all three
in $\Lset^{-}$ would therefore contradict Terui's consistency theorem~\cite[Theorem~31]{Terui2026}.
Thus at least one of the three proofs must instantiate a universal formula
on the left with an abstraction term containing a free variable.

In the proof of Proposition~\ref{prop:diagonal-without-parameter}, we used
Condition~\ref{cond:obs-shift} to obtain $H(I_{\diag})\Vdash 0$.
Introduce a parameter $p$ into $I_v$ and suppose that
$\mult{I_{\diag}(p)}{5}\Rightarrow 0$ is derivable for every term $p$.
We may then replace $p$ by $p^+$ in the conclusion of
Condition~\ref{cond:obs-shift}. Indeed, by cut, $H(I_{\diag}(p))\Vdash I_{\diag}(p^+)$
and $\mult{I_{\diag}(p^+)}{5}\Rightarrow 0$ together yield $H(I_{\diag}(p))\Vdash 0$.
This is why we take $\forall p\,L(I_v(p))$ as the membership condition
of the diagonal set in the next section.

\section{\texorpdfstring{$\suc$}{σ}-invariance and diagonalization}
\label{sec:diagonal}

\subsection{\texorpdfstring{$\suc$}{σ}-invariance}
Starting with a set $v$, iterate the operation $\suc$ to obtain the sequence
\[
  v,\ \suc(v),\ \suc^2(v),\ \ldots\,.
\]
The intuition behind $\suc$-invariance is that every term of this sequence
belongs to a set $p$. We write $\sInv_v(p)$ for the formula expressing that
$v$ is $\suc$-invariant in $p$. Before constructing $\suc$ and $\sInv_v(p)$,
we state the conditions needed for diagonalization.

Let $\sInv_v(p)$ be a single formula in which arbitrary terms can be
substituted for the variables $v,p$. Assume that it satisfies the following
three conditions.
\begin{enumerate}
  \item\label{cond:report} For all terms $v,p$, the sequent
    $\sInv_v(p) \Rightarrow H(v\in v)$ is derivable.
  \item\label{cond:shift} For every term $p$ there is a term $p^+$ such that,
    for every term $v$, we have $H(\sInv_v(p)) \Vdash \sInv_v(p^+)$.
  \item\label{cond:build} There is a term $\quadr$ such that, for every term $v$,
    we have $v\in v \Vdash \sInv_v(\quadr)$.
\end{enumerate}
In the rest of this section, we derive a contradiction on the assumption
that we can construct such an operation $\suc$ and formula $\sInv_v(p)$.

\subsection{The diagonal set}

To match the conclusion of Corollary~\ref{cor:low-from-H}, we replace the
membership condition $\neg(v\in v)$ of Russell's set $\russel$ by
$L(\sInv_v(p))$. We quantify universally over $p$ so that this condition
also applies to the term $p^+$ supplied by Condition~\ref{cond:shift}.
\begin{definition}
  We define the \emph{diagonal set} $\diag$ by
  \[
  \diag
  := \{ v \mid \forall p\,L(\sInv_v(p))\}
  = \{ v \mid \forall p\,(\sInv_v(p) \to (\sInv_v(p) \to 0)) \}.
  \]
\end{definition}
In classical logic, $\diag$ has the same membership condition as Russell's set.
Indeed, $L(A)$ is classically equivalent to $\neg A$, and $H(A)$ to $A$.
By Condition~\ref{cond:report}, if $\sInv_v(p)$ holds for some $p$, then $v\in v$.
Conversely, if $v\in v$, we obtain $\sInv_v(\quadr)$ by Condition~\ref{cond:build}
and contraction. Thus in classical logic we have
\[
  v\in\diag \quad\longleftrightarrow\quad
  \forall p\,\neg\sInv_v(p) \quad\longleftrightarrow\quad \neg(v\in v).
\]
In particular, substituting $\diag$ itself for $v$ yields Russell's paradox.

The next two lemmas follow from the definition of $\diag$ alone,
without any of the three conditions.
\begin{lemma}\label{lem:HsInv--d-in-d}
  Let $z$ be a variable that does not occur free in
  $\forall p\,L(\sInv_{\diag}(p))$. For every natural number $n$,
  the following inference is derivable.
  \[
  \infer{
    \Rightarrow \diag \in \diag
  }{
    \mult{H(\sInv_{\diag}(z))}{n} \Rightarrow 0
  }
  \]
\end{lemma}
\begin{proof}
  Applying Corollary~\ref{cor:low-from-H} leaves the left-hand side empty,
  so we can apply the right rule for universal quantification with
  $z$ as the eigenvariable.
  \begin{equation}\label{eq:diag-intro}
    \infer[\mathord{\in}\mathrm{R}]{\Rightarrow \diag\in\diag}{
      \infer[\forall\mathrm{R}]{\Rightarrow \forall p\,L(\sInv_{\diag}(p))}{
        \infer[\text{Corollary~\ref{cor:low-from-H}}]{
          \Rightarrow L(\sInv_{\diag}(z))
        }{
          \mult{H(\sInv_{\diag}(z))}{n} \Rightarrow 0
        }
      }
    }
  \end{equation}
\end{proof}

From $\diag\in\diag$ we obtain $\forall p\,L(\sInv_{\diag}(p))$ by the
definition of $\diag$. Thus for any term $z$, two additional copies of
$\sInv_{\diag}(z)$ suffice to derive $0$.
\begin{lemma}\label{lem:diag-pair}
  For every term $z$, the sequent
  $\diag\in\diag,\mult{\sInv_{\diag}(z)}{2} \Rightarrow 0$ is derivable.
\end{lemma}
\begin{proof}
  We apply $L(\sInv_{\diag}(z))$ to two copies of $\sInv_{\diag}(z)$
  and then use $(\forall\mathrm{L})$ followed by $(\mathord{\in}\mathrm{L})$.
  If the instantiating term $z$ is an abstraction term containing a free
  variable, this application of $(\forall\mathrm{L})$ is forbidden in
  $\Lset^{-}$ (see the proof of Lemma~\ref{lem:diag-self}).
  \[
    \infer[\mathord{\in}\mathrm{L}]{\diag\in\diag,\mult{\sInv_{\diag}(z)}{2} \Rightarrow 0}{
      \infer[\forall\mathrm{L}]{\forall p\,L(\sInv_{\diag}(p)),\mult{\sInv_{\diag}(z)}{2} \Rightarrow 0}{
        \infer[\mathord{\to}\mathrm{L}]{L(\sInv_{\diag}(z)),\mult{\sInv_{\diag}(z)}{2} \Rightarrow 0}{
          \infer[\mathrm{id}]{\sInv_{\diag}(z) \Rightarrow \sInv_{\diag}(z)}{}
          &
          \infer[\mathord{\to}\mathrm{L}]{\neg \sInv_{\diag}(z),\sInv_{\diag}(z) \Rightarrow 0}{
            \infer[\mathrm{id}]{\sInv_{\diag}(z) \Rightarrow \sInv_{\diag}(z)}{}
            &
            \infer[\mathrm{id}]{0 \Rightarrow 0}{}
          }
        }
      }
    }
    \qedhere
  \]
\end{proof}

\subsection{Deriving a contradiction by diagonalization}
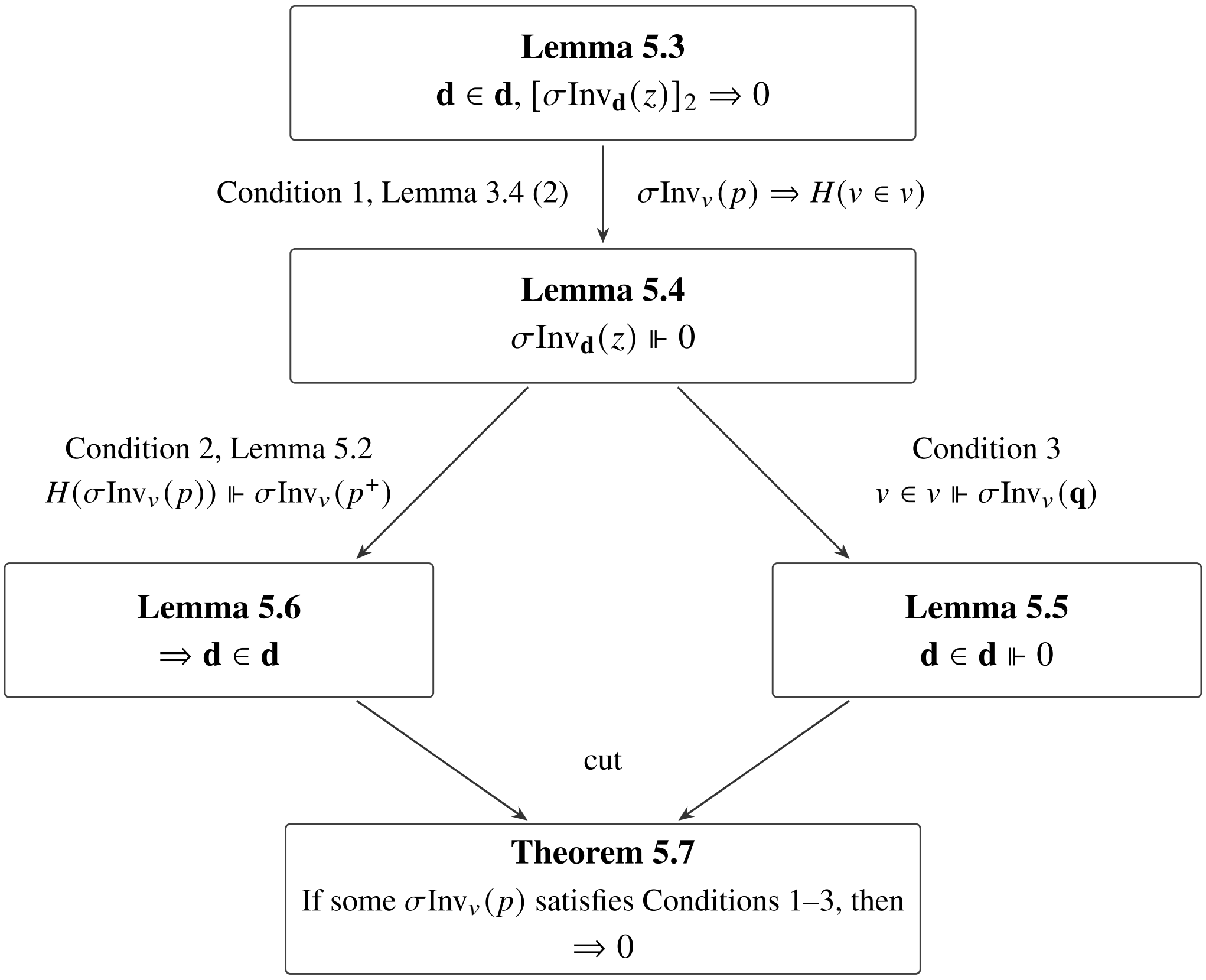
\begin{figure}[!htbp]
  \centering
  \begin{tikzpicture}[proof diagram]
    \node[statement] (pair)
      {\textbf{Lemma~\ref{lem:diag-pair}}\\[2pt]
       $\diag\in\diag,\mult{\sInv_{\diag}(z)}{2}\Rightarrow 0$};
    \node[statement, below=12mm of pair] (five)
      {\textbf{Lemma~\ref{lem:diag-five}}\\[2pt]
       $\sInv_{\diag}(z)\Vdash 0$};
    \draw[proof arrow] (pair.south) --
      node[reason, left=3mm] {Condition~\ref{cond:report}, Lemma~\ref{lem:lift-H}~\eqref{eq:lift-zero}}
      node[reason, right=3mm] {$\sInv_v(p)\Rightarrow H(v\in v)$}
      (five.north);

    \node[branch, below=20mm of five, xshift=-43mm] (self)
      {\textbf{Lemma~\ref{lem:diag-self}}\\[2pt]
       $\Rightarrow\diag\in\diag$};
    \node[branch, below=20mm of five, xshift=43mm] (zero)
      {\textbf{Lemma~\ref{lem:diag-self-zero}}\\[2pt]
       $\diag\in\diag\Vdash 0$};
    \draw[proof arrow] ([xshift=-8mm]five.south) -- ([xshift=15mm]self.north);
    \draw[proof arrow] ([xshift=8mm]five.south) -- ([xshift=-15mm]zero.north);
    \node[reason] at ([yshift=10mm]self.north)
      {Condition~\ref{cond:shift}, Lemma~\ref{lem:HsInv--d-in-d}\\[2pt]
       $H(\sInv_v(p))\Vdash\sInv_v(p^+)$};
    \node[reason] at ([yshift=10mm]zero.north)
      {Condition~\ref{cond:build}\\[2pt]
       $v\in v\Vdash\sInv_v(\quadr)$};

    \node[statement, below=14mm of self, xshift=43mm] (conclusion)
      {\textbf{Theorem~\ref{thm:diagonal}}\\[2pt]
       \small If some $\sInv_v(p)$ satisfies Conditions~\ref{cond:report}--\ref{cond:build}, then\\[2pt]
       $\Rightarrow 0$};
    \draw[proof arrow] ([xshift=15mm]self.south) -- ([xshift=-8mm]conclusion.north);
    \draw[proof arrow] ([xshift=-15mm]zero.south) -- ([xshift=8mm]conclusion.north);
    \node[reason] at ([yshift=7mm]conclusion.north) {$\mathrm{cut}$};
  \end{tikzpicture}
  \caption{Diagonalization and the role of the three conditions in deriving a contradiction}
  \label{fig:diagonal}
\end{figure}

Figure~\ref{fig:diagonal} outlines the proof. We first use
Condition~\ref{cond:report} to prove Lemma~\ref{lem:diag-five}.
The proof then splits into two branches. On the left, Condition~\ref{cond:shift}
gives $\Rightarrow\diag\in\diag$. On the right, Condition~\ref{cond:build}
gives $\diag\in\diag\Vdash 0$. Finally, we combine the two branches by cut.

By Condition~\ref{cond:report}, five copies of the formula expressing
the $\suc$-invariance of $\diag$ suffice to derive $0$.
\begin{lemma}\label{lem:diag-five}
  For every term $z$, the following sequent is derivable.
  \[
    \mult{\sInv_{\diag}(z)}{5} \Rightarrow 0
  \]
\end{lemma}
\begin{proof}
  Applying~\eqref{eq:lift-zero} of Lemma~\ref{lem:lift-H} to the sequent in
  Lemma~\ref{lem:diag-pair} replaces $\diag\in\diag$ by $H(\diag\in\diag)$
  on the left and doubles the number of copies of $\sInv_{\diag}(z)$ from
  two to four. Cutting against $\sInv_{\diag}(z) \Rightarrow H(\diag\in\diag)$
  from Condition~\ref{cond:report} gives the desired sequent.
  \begin{equation}\label{eq:diag-five}
    \infer[\mathrm{cut}]{\mult{\sInv_{\diag}(z)}{5} \Rightarrow 0}{
      \infer[\text{Condition~\ref{cond:report}}]{
        \sInv_{\diag}(z) \Rightarrow H(\diag\in\diag)
      }{}
      &
      \infer[\eqref{eq:lift-zero}]{H(\diag\in\diag),\mult{\sInv_{\diag}(z)}{4} \Rightarrow 0}{
        \infer[\text{Lemma~\ref{lem:diag-pair}}]{
          \diag\in\diag,\mult{\sInv_{\diag}(z)}{2} \Rightarrow 0
        }{}
      }
    }
  \end{equation}
\end{proof}

Condition~\ref{cond:build} and Lemma~\ref{lem:diag-five} now give a
contradiction from finitely many copies of $\diag\in\diag$.
\begin{lemma}\label{lem:diag-self-zero}
  We have $\diag\in\diag \Vdash 0$.
\end{lemma}
\begin{proof}
  By Condition~\ref{cond:build}, the sequent
  $\mult{\diag\in\diag}{n} \Rightarrow \sInv_{\diag}(\quadr)$ is derivable
  for some term $\quadr$ and some natural number $n$.
  We apply Lemma~\ref{lem:diag-five} to $\quadr$ and use this derivation
  to cut away the five copies of $\sInv_{\diag}(\quadr)$ one at a time.
  This leaves $5n$ copies of $\diag\in\diag$ on the left.
  \[
    \infer[\mathrm{cut}\times 5]{\mult{\diag\in\diag}{5n} \Rightarrow 0}{
      \infer[\text{Condition~\ref{cond:build}}]{\mult{\diag\in\diag}{n} \Rightarrow \sInv_{\diag}(\quadr)}{}
      &
      \infer[\text{Lemma~\ref{lem:diag-five}}]{\mult{\sInv_{\diag}(\quadr)}{5} \Rightarrow 0}{}
    }
    \qedhere
  \]
\end{proof}

Condition~\ref{cond:shift} and Lemma~\ref{lem:diag-five}, in turn, allow us to
derive the self-membership of $\diag$ without assumptions.
\begin{lemma}\label{lem:diag-self}
  The sequent $\Rightarrow \diag\in\diag$ is derivable.
\end{lemma}
\begin{proof}
  Let $z$ be a variable that does not occur free in $\forall p\,L(\sInv_{\diag}(p))$.
  By Lemma~\ref{lem:HsInv--d-in-d}, it suffices to derive
  $\mult{H(\sInv_{\diag}(z))}{n} \Rightarrow 0$ for some natural number $n$.

  By Condition~\ref{cond:shift}, the sequent
  $\mult{H(\sInv_{\diag}(z))}{m} \Rightarrow \sInv_{\diag}(z^+)$ is derivable
  for some term $z^+$ and some natural number $m$.
  Apply Lemma~\ref{lem:diag-five} to $z^+$. Its proof invokes
  Lemma~\ref{lem:diag-pair}, where $(\forall\mathrm{L})$ now instantiates
  $p$ in $\forall p\,L(\sInv_{\diag}(p))$ with $z^+$.
  The term $z^+$ constructed in Definition~\ref{def:p-plus} is an abstraction
  term in which $z$ occurs free. Hence this application of the left rule for
  universal quantification is forbidden in $\Lset^{-}$.

  Using the derivation supplied by Condition~\ref{cond:shift}, we cut away
  the five copies of $\sInv_{\diag}(z^+)$ on the left in Lemma~\ref{lem:diag-five}
  one at a time. This yields $\mult{H(\sInv_{\diag}(z))}{5m} \Rightarrow 0$,
  so we may take $n=5m$.
  \[
    \infer[\text{Lemma~\ref{lem:HsInv--d-in-d}}]{\Rightarrow \diag\in\diag}{
      \infer[\mathrm{cut}\times 5]{\mult{H(\sInv_{\diag}(z))}{5m} \Rightarrow 0}{
        \infer[\text{Condition~\ref{cond:shift}}]{
          \mult{H(\sInv_{\diag}(z))}{m} \Rightarrow \sInv_{\diag}(z^+)
        }{}
        &
        \infer[\text{Lemma~\ref{lem:diag-five}}]{
          \mult{\sInv_{\diag}(z^+)}{5} \Rightarrow 0
        }{}
      }
    }
    \qedhere
  \]
\end{proof}

\begin{samepage}
\begin{theorem}
  If there exists a formula $\sInv_v(p)$ satisfying
  Conditions~\ref{cond:report}--\ref{cond:build}, then $\MTLset$ is inconsistent.\label{thm:diagonal}
\end{theorem}
\begin{proof}
  By Lemma~\ref{lem:diag-self-zero}, the sequent
  $\mult{\diag\in\diag}{k}\Rightarrow 0$ is derivable for some natural number $k$.
  Using $\Rightarrow \diag\in\diag$ from Lemma~\ref{lem:diag-self}, we cut
  away the copies of $\diag\in\diag$ on the left one at a time.
  \[
    \infer[\mathrm{cut}\times k]{\Rightarrow 0}{
      \infer[\text{Lemma~\ref{lem:diag-self}}]{\Rightarrow \diag\in\diag}{}
      &
      \infer[\text{Lemma~\ref{lem:diag-self-zero}}]{\mult{\diag\in\diag}{k}\Rightarrow 0}{}
    }
    \qedhere
  \]
\end{proof}
\end{samepage}

\section{Constructing a formula for \texorpdfstring{$\suc$}{σ}-invariance}
\label{sec:inv-construction}

To apply Theorem~\ref{thm:diagonal}, we construct a formula $\sInv_v(p)$
that satisfies the three conditions of the preceding section.
Write $\condmem{t}{p}$ for the condition we want each term $t$ of the sequence
$v,\suc(v),\suc^2(v),\ldots$ to satisfy.
The formula $\sInv_v(p)$ combines the condition $\condmem{v}{p}$ at the initial point
with a closure condition that allows us to pass from $\condmem{t}{p}$
to $\condmem{\suc(t)}{p}$ at the next term.

\begin{figure}[!htbp]
  \centering
  \begin{tikzpicture}[proof diagram,
    condition/.style={branch, font=\small, minimum width=48mm, minimum height=20mm}]
    \node[statement] (inv)
      {\textbf{Definition~\ref{def:sinv}}\quad
       $\sInv_v(p)=\underbrace{(\condmem{v}{p})}_{\text{initial point}}\wedge
                     \underbrace{\sCl(p)^2}_{\text{closure}}$};
    \node[condition, below=10mm of inv, xshift=-53mm] (report)
      {\small\textbf{Condition~\ref{cond:report}} (Prop.~\ref{prop:inv-report})\\[2pt]
       Right conjunct of $\condmem{v}{p}$\\[3pt]
       $\sInv_v(p)\Rightarrow H(v\in v)$};
    \node[condition, below=10mm of inv] (build)
      {\small\textbf{Condition~\ref{cond:build}} (Prop.~\ref{prop:inv-build})\\[2pt]
       Derive $\Rightarrow \sCl(\quadr)$\\[3pt]
       $v\in v\Vdash\sInv_v(\quadr)$};
    \node[condition, below=10mm of inv, xshift=53mm] (shift)
      {\small\textbf{Condition~\ref{cond:shift}} (Prop.~\ref{prop:inv-shift})\\[2pt]
       Transfer closure from $p$ to $p^+$\\[3pt]
       $H(\sInv_v(p))\Vdash\sInv_v(p^+)$};
    \draw[proof arrow] ([xshift=-21mm]inv.south) -- (report.north);
    \draw[proof arrow] (inv.south) -- (build.north);
    \draw[proof arrow] ([xshift=21mm]inv.south) -- (shift.north);

    \node[statement, below=13mm of build, minimum height=10mm] (conclusion)
      {\textbf{Theorem~\ref{thm:contradiction}}\qquad $\Rightarrow 0$};
    \draw[proof arrow] (report.south) -- ([xshift=-21mm]conclusion.north);
    \draw[proof arrow] (build.south) --
      node[reason, right=2mm] {Diagonalization\\(Theorem~\ref{thm:diagonal})} (conclusion.north);
    \draw[proof arrow] (shift.south) -- ([xshift=21mm]conclusion.north);
  \end{tikzpicture}
  \caption{Construction of $\sInv_v(p)$ and verification of the three conditions}
  \label{fig:inv-construction}
\end{figure}
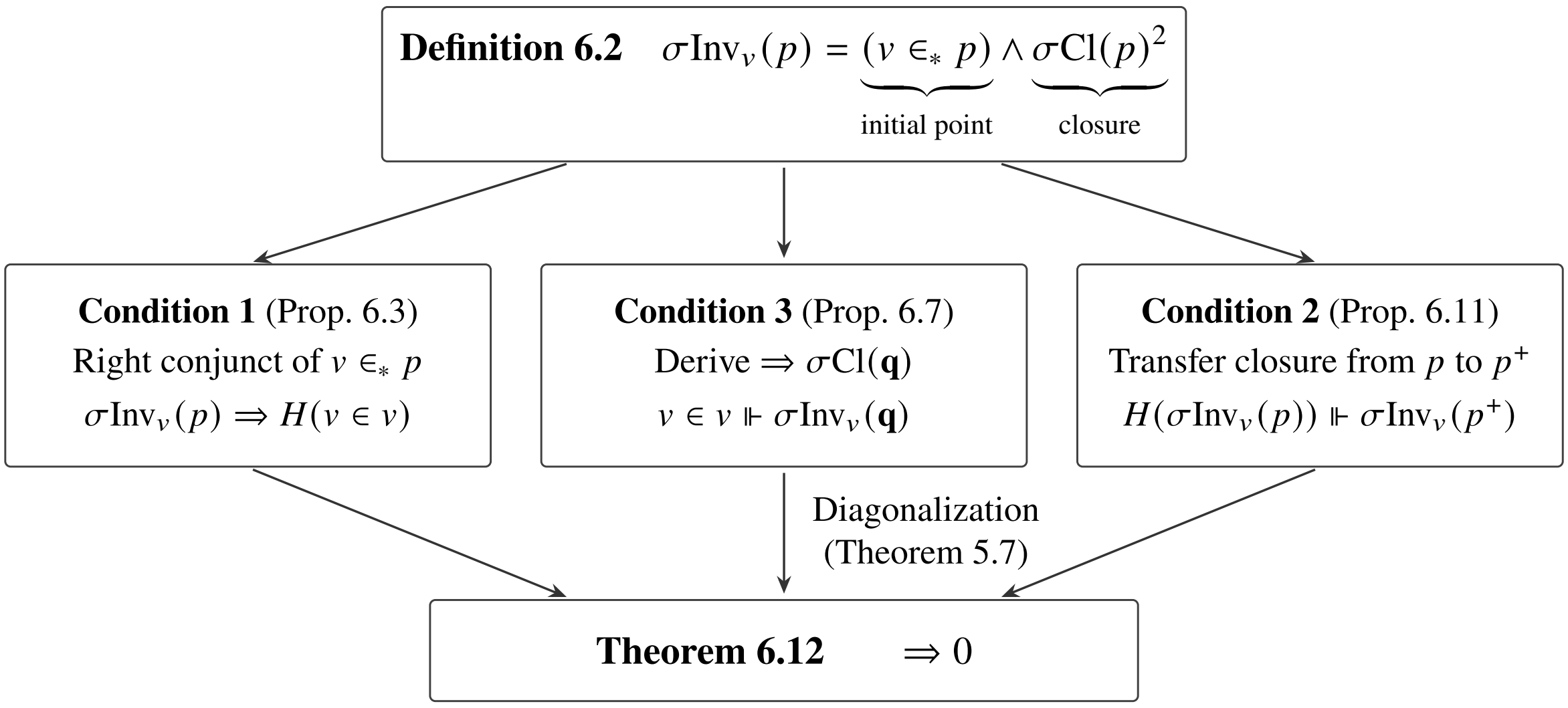

Figure~\ref{fig:inv-construction} outlines the proofs of the three conditions.
Condition~\ref{cond:report} follows from the condition at the initial point alone.
For the other two, we must establish both the initial condition and closure.
We first construct the fourfold self-membership set $\quadr$, whose closure we can prove
without assumptions (Condition~\ref{cond:build}).
We then use the closure of $p$ to construct a new set $p^+$ (Condition~\ref{cond:shift}).

\subsection{The initial point and closure (Condition~\ref{cond:report})}

We begin by relating the self-membership of two consecutive terms $t$ and $\suc(t)$.
To make Proposition~\ref{prop:square} applicable, we square $t\in t$ and then apply $H$.
We take the resulting formula as the condition for membership in $\suc(t)$.
\begin{definition}\label{def:suc}
  Given a term $v$, choose a variable $w$ that does not occur free in $v$ and set
  \[
    \suc(v) := \{ w \mid H((v\in v)^2) \}.
  \]
  We also put $\suc^0(v):=v$ and $\suc^{n+1}(v):=\suc(\suc^n(v))$.
\end{definition}

Since $w$ does not occur free in the defining formula, $u\in\suc(t)$ and
$H((t\in t)^2)$ are interderivable for every term $u$.
In particular, taking $u=\suc(t)$ gives
\begin{equation}\label{eq:suc-self}
  \suc(t)\in\suc(t) \Rightarrow H((t\in t)^2),
  \qquad
  H((t\in t)^2) \Rightarrow \suc(t)\in\suc(t).
\end{equation}
We will use the sequent on the right to pass from $t$ to $\suc(t)$
when proving the closure of $\quadr$.
The sequent on the left, together with Proposition~\ref{prop:square} for $m=1$,
gives $\suc(t)\in\suc(t)\Rightarrow H(t\in t)^n$ for every positive integer $n$.
This passage from $\suc(t)$ back to $t$ will be crucial in the construction of $p^+$.

For each term $t$ of the sequence we now require $H(t\in t)$ in addition to $t\in p$.
At the initial point $t=v$, this gives precisely the conclusion of Condition~\ref{cond:report}.
\begin{definition}\label{def:sinv}
  Given terms $v,p,t$, choose a variable $u$ that does not occur free in $p$ and define
  \[
    \begin{aligned}
      \condmem{t}{p} &:= (t\in p)\wedge H(t\in t) && \text{($H$-guarded membership)},\\
      \sCl(p) &:= \forall u\,\bigl(\condmem{u}{p}\to (\condmem{\suc(u)}{p})^2\bigr) && \text{($\suc$-closure)},\\
      \sInv_v(p) &:= (\condmem{v}{p})\wedge \sCl(p)^2 && \text{(initial point and closure)}.
    \end{aligned}
  \]
  We call $H(t\in t)$ the \emph{$H$-self-membership} of $t$.
  We call $\condmem{t}{p}$ \emph{$H$-guarded membership} of $t$ in $p$.
  It requires both membership of $t$ in $p$ and $H$-self-membership of $t$.
  The formula $\sCl(p)$ expresses the \emph{$\suc$-closure} of $p$.
\end{definition}

\begin{proposition}[Condition~\ref{cond:report}]\label{prop:inv-report}
  For all terms $v,p$, the sequent $\sInv_v(p)\Rightarrow H(v\in v)$ is derivable.
\end{proposition}
\begin{proof}
  The right conjunct of the initial condition $\condmem{v}{p}$ gives the $H$-self-membership of $v$.
  \[
    \infer[\wedge\mathrm{L}_1]{\sInv_v(p)\Rightarrow H(v\in v)}{
      \infer[\wedge\mathrm{L}_2]{\condmem{v}{p}\Rightarrow H(v\in v)}{
        \infer[\mathrm{id}]{H(v\in v)\Rightarrow H(v\in v)}{}
      }
    }
    \qedhere
  \]
\end{proof}

\paragraph{One application of closure.}
Instantiating $\sCl(p)$ at $t$ allows us to derive two copies of $\condmem{\suc(t)}{p}$
from one copy of $\condmem{t}{p}$.
In $\Lset^{-}$, the following application of $(\forall\mathrm{L})$ is allowed
only if $t$ is a variable or a closed term (see the proof of Proposition~\ref{prop:inv-shift}).
\begin{equation}\label{eq:inv-step}
  \infer[\forall\mathrm{L}]{\sCl(p),\condmem{t}{p}\Rightarrow (\condmem{\suc(t)}{p})^2}{
    \infer[\mathord{\to}\mathrm{L}]{\condmem{t}{p}\to (\condmem{\suc(t)}{p})^2,\condmem{t}{p}\Rightarrow (\condmem{\suc(t)}{p})^2}{
      \infer[\mathrm{id}]{\condmem{t}{p}\Rightarrow \condmem{t}{p}}{}
      &
      \infer[\mathrm{id}]{(\condmem{\suc(t)}{p})^2\Rightarrow (\condmem{\suc(t)}{p})^2}{}
    }
  }
\end{equation}
Both squares in Definition~\ref{def:sinv} play a role in the proof of Condition~\ref{cond:shift}.
The square $(\condmem{\suc(t)}{p})^2$ on the right allows us to use Proposition~\ref{prop:square}.
Moreover, applying~\eqref{eq:lift-H} to $\condmem{t}{p}$ in~\eqref{eq:inv-step}
produces two copies of $\sCl(p)$ on the left.
We chose $\sCl(p)^2$ as the right conjunct of $\sInv_v(p)$ so that a single copy of
$\sInv_v(p)$ supplies both copies of $\sCl(p)$ (Lemma~\ref{lem:inv-transfer}).

\paragraph{Membership of each term of the sequence.}
The intuition from the preceding section can now be made precise.
For every natural number $n$, we can derive
\[
  \mult{\sInv_v(p)}{n+1}\Rightarrow \suc^n(v)\in p.
\]
Indeed, from one copy of $\sInv_v(p)$ we take the left conjunct $\condmem{v}{p}$.
From each of the remaining $n$ copies we obtain one copy of $\sCl(p)$
via the right conjunct $\sCl(p)^2$.
Applying~\eqref{eq:inv-step} $n$ times and retaining one of the two copies at each step
gives $\condmem{\suc^n(v)}{p}$, whose left conjunct is the desired formula.
Here $A^2\Rightarrow A$ follows by left weakening and $(\cdot\mathrm{L})$.
At step $k+1$ we instantiate the universal quantifier with $\suc^k(v)$.
If $v$ is a variable, $\Lset^{-}$ forbids this instantiation from the second step onward.
In what follows we need only the single step~\eqref{eq:inv-step}.

\subsection{The fourfold self-membership set \texorpdfstring{$\quadr$}{q} (Condition~\ref{cond:build})}

For Condition~\ref{cond:build}, we must derive
$(\condmem{v}{\quadr})\wedge \sCl(\quadr)^2$ from finitely many copies of $v\in v$.
If we can derive $\sCl(\quadr)$ without assumptions, the only use of $v\in v$
will be to establish the initial condition $\condmem{v}{\quadr}$.

How many copies of $t\in t$ suffice to produce as many copies of
$\suc(t)\in\suc(t)$ as we need?
By~\eqref{eq:suc-self}, one copy of $H((t\in t)^2)$ gives one copy of
$\suc(t)\in\suc(t)$. Taking $A=(t\in t)^2$ and $m=0$
in Proposition~\ref{prop:square} yields
\[
  \underbrace{\bigl((t\in t)^2\bigr)^2}_{(t\in t)^4}
  \Rightarrow H((t\in t)^2)^n \qquad(n\geq 1).
\]
We take the formula on the left as the condition for membership in $\quadr$.
Here and below, $A^4=(A^2)^2$ and $A^8=(A^4)^2$.

\begin{definition}\label{def:quadr}
  We call $\quadr:=\{u\mid (u\in u)^4\}$ the \emph{fourfold self-membership set}.
\end{definition}

We will use two inferences, one that squares both sides of a sequent
and one that derives $H(A)$ from $A$.
Squaring both sides of $A\Rightarrow B$ uses its derivation twice.
\[
  \infer[\cdot\mathrm{L}]{A^2\Rightarrow B^2}{
    \infer[\cdot\mathrm{R}]{A,A\Rightarrow B^2}{
      A\Rightarrow B & A\Rightarrow B
    }
  }
  \qquad
  \infer[\mathord{\to}\mathrm{R}]{A\Rightarrow H(A)}{
    \infer[\mathrm{WL}]{\neg A,A\Rightarrow A}{
      \infer[\mathrm{id}]{A\Rightarrow A}{}
    }
  }
\]

\begin{samepage}
\begin{lemma}[$H$-guarded membership and fourfold self-membership]\label{lem:quadr-mem}
  For every term $t$, the formulas $\condmem{t}{\quadr}$ and $(t\in t)^4$ are interderivable.
\end{lemma}
\begin{proof}
  Recall that $\condmem{t}{\quadr}$ abbreviates $(t\in\quadr)\wedge H(t\in t)$.
  From its left conjunct $t\in \quadr$ we derive $(t\in t)^4$ by the left rule for membership.
  Conversely, the right rule for membership gives $t\in \quadr$ from $(t\in t)^4$.
  We can also take one copy of $t\in t$ from $(t\in t)^4$ and derive $H(t\in t)$.
  Applying $(\wedge\mathrm{R})$ to these two derivations yields
  $(t\in t)^4\Rightarrow \condmem{t}{\quadr}$.
  \[
    \infer[\wedge\mathrm{L}_1]{\condmem{t}{\quadr}\Rightarrow (t\in t)^4}{
      \infer[\mathord{\in}\mathrm{L}]{t\in \quadr\Rightarrow (t\in t)^4}{
        \infer[\mathrm{id}]{(t\in t)^4\Rightarrow (t\in t)^4}{}
      }
    }
    \qquad
    \infer[\wedge\mathrm{R}]{(t\in t)^4\Rightarrow \condmem{t}{\quadr}}{
      \infer[\mathord{\in}\mathrm{R}]{(t\in t)^4\Rightarrow t\in \quadr}{
        \infer[\mathrm{id}]{(t\in t)^4\Rightarrow (t\in t)^4}{}
      }
      &
      \infer[\mathord{\to}\mathrm{R}]{(t\in t)^4\Rightarrow H(t\in t)}{
        \infer[\mathrm{WL}]{\neg(t\in t),(t\in t)^4\Rightarrow t\in t}{
          \infer[\cdot\mathrm{L}]{(t\in t)^4\Rightarrow t\in t}{
            \infer[\mathrm{WL}]{(t\in t)^2,(t\in t)^2\Rightarrow t\in t}{
              \infer[\cdot\mathrm{L}]{(t\in t)^2\Rightarrow t\in t}{
                \infer[\mathrm{WL}]{t\in t,t\in t\Rightarrow t\in t}{
                  \infer[\mathrm{id}]{t\in t\Rightarrow t\in t}{}
                }
              }
            }
          }
        }
      }
    }
    \qedhere
  \]
\end{proof}
\end{samepage}

\begin{lemma}[$\suc$-closure of the fourfold self-membership set]\label{lem:quadr-closed}
  The sequent $\Rightarrow \sCl(\quadr)$ is derivable.
\end{lemma}
\begin{proof}
  It suffices to derive $\condmem{t}{\quadr}\Rightarrow (\condmem{\suc(t)}{\quadr})^2$
  for a fresh variable $t$.
  By Lemma~\ref{lem:quadr-mem}, four copies of $\suc(t)\in\suc(t)$ suffice
  for one copy of $\condmem{\suc(t)}{\quadr}$.
  We need two copies of $\condmem{\suc(t)}{\quadr}$ on the right,
  so we produce eight copies of $\suc(t)\in\suc(t)$.
  We begin by applying Proposition~\ref{prop:square} with $A=(t\in t)^2$, $m=0$, and $n=8$.
  \[
    \infer[\mathrm{cut}]{\condmem{t}{\quadr}\Rightarrow H((t\in t)^2)^8}{
      \infer[\text{Lemma~\ref{lem:quadr-mem}}]{
        \condmem{t}{\quadr}\Rightarrow (t\in t)^4
      }{}
      &
      \infer[\text{Prop.~\ref{prop:square}}]{(t\in t)^4\Rightarrow H((t\in t)^2)^8}{}
    }
  \]

  Next we square both sides of the right-hand sequent in~\eqref{eq:suc-self}
  three times. We also square both sides of
  $(\suc(t)\in\suc(t))^4\Rightarrow \condmem{\suc(t)}{\quadr}$
  from Lemma~\ref{lem:quadr-mem} once. We then cut the resulting sequents.
  \[
    \infer[\mathrm{cut}]{H((t\in t)^2)^8\Rightarrow (\condmem{\suc(t)}{\quadr})^2}{
      H((t\in t)^2)^8\Rightarrow (\suc(t)\in\suc(t))^8
      &
      (\suc(t)\in\suc(t))^8\Rightarrow (\condmem{\suc(t)}{\quadr})^2
    }
  \]
  Cutting the conclusions of these two displays on $H((t\in t)^2)^8$ gives
  $\condmem{t}{\quadr}\Rightarrow (\condmem{\suc(t)}{\quadr})^2$.
  Applying $(\mathord{\to}\mathrm{R})$ and then $(\forall\mathrm{R})$ yields
  $\Rightarrow \sCl(\quadr)$.
\end{proof}

\begin{proposition}[Condition~\ref{cond:build}]\label{prop:inv-build}
  For every term $v$, the sequent $\mult{v\in v}{4}\Rightarrow \sInv_v(\quadr)$ is derivable.
\end{proposition}
\begin{proof}
  At the initial point we combine four copies of $v\in v$ by $(\cdot\mathrm{R})$
  and apply Lemma~\ref{lem:quadr-mem}.
  The sequent $\Rightarrow \sCl(\quadr)$ of Lemma~\ref{lem:quadr-closed}
  has an empty left-hand side, so using its derivation twice still leaves the left-hand side empty.
  \[
    \infer[\wedge\mathrm{R}]{\mult{v\in v}{4}\Rightarrow \sInv_v(\quadr)}{
      \infer[\mathrm{cut}]{\mult{v\in v}{4}\Rightarrow \condmem{v}{\quadr}}{
        \mult{v\in v}{4}\Rightarrow (v\in v)^4
        &
        (v\in v)^4\Rightarrow \condmem{v}{\quadr}
      }
      &
      \infer[\mathrm{WL}]{\mult{v\in v}{4}\Rightarrow \sCl(\quadr)^2}{
        \infer[\cdot\mathrm{R}]{\Rightarrow \sCl(\quadr)^2}{
          \Rightarrow \sCl(\quadr) & \Rightarrow \sCl(\quadr)
        }
      }
    }
    \qedhere
  \]
\end{proof}

\subsection{Applying \texorpdfstring{$H$}{H} twice to the closure step (preparing for Condition~\ref{cond:shift})}

It remains to prove Condition~\ref{cond:shift}.
Given an arbitrary term $p$, we must construct a term $p^+$ independent of $v$
such that, for every term $v$, we can derive $(\condmem{v}{p^+})\wedge \sCl(p^+)^2$
from finitely many copies of $H(\sInv_v(p))$.

We start with the closure step~\eqref{eq:inv-step} for $p$.
Rule~\eqref{eq:lift-H} of Lemma~\ref{lem:lift-H} applies $H$ to one assumption
while doubling the remaining assumptions.
The first application yields two copies of $\sCl(p)$, which we replace
by a single copy of $\sInv_v(p)$.
The second acts on this copy of $\sInv_v(p)$.

\begin{lemma}\label{lem:inv-transfer}
  For all terms $v,p,t$, the following sequent is derivable.
  \[
    H(\sInv_v(p)),H(\condmem{t}{p})^2 \Rightarrow H(\condmem{\suc(t)}{p})^4.
  \]
\end{lemma}
\begin{proof}
  \emph{First application.} Apply~\eqref{eq:lift-H} to $\condmem{t}{p}$.
  Then combine the two copies of $\sCl(p)$ by $(\cdot\mathrm{L})$
  to form $\sCl(p)^2$, the right conjunct of $\sInv_v(p)$.
  \[
    \infer[\wedge\mathrm{L}_2]{\sInv_v(p),H(\condmem{t}{p})\Rightarrow H((\condmem{\suc(t)}{p})^2)}{
      \infer[\cdot\mathrm{L}]{\sCl(p)^2,H(\condmem{t}{p})\Rightarrow H((\condmem{\suc(t)}{p})^2)}{
        \infer[\eqref{eq:lift-H}]{H(\condmem{t}{p}),\sCl(p),\sCl(p)\Rightarrow H((\condmem{\suc(t)}{p})^2)}{
          \infer[\eqref{eq:inv-step}]{\condmem{t}{p},\sCl(p)\Rightarrow (\condmem{\suc(t)}{p})^2}{}
        }
      }
    }
  \]
  \emph{Second application.} Applying~\eqref{eq:lift-H} to $\sInv_v(p)$
  now yields two copies of $H(\condmem{t}{p})$.
  \[
    \infer[\cdot\mathrm{L}]{H(\sInv_v(p)),H(\condmem{t}{p})^2\Rightarrow H^2((\condmem{\suc(t)}{p})^2)}{
      \infer[\eqref{eq:lift-H}]{H(\sInv_v(p)),H(\condmem{t}{p}),H(\condmem{t}{p})\Rightarrow H^2((\condmem{\suc(t)}{p})^2)}{
        \sInv_v(p),H(\condmem{t}{p})\Rightarrow H((\condmem{\suc(t)}{p})^2)
      }
    }
  \]
  \emph{The fourth power on the right.}
  Since the consequent in the closure condition is a square, the right-hand side
  has the form $H^2(A^2)$. By Proposition~\ref{prop:square} we can therefore derive
  any positive number of copies of $H(A)$.
  As we will see, two pairs suffice, so we take $m=2$ and $n=4$.
  \[
    \infer[\mathrm{cut}]{H(\sInv_v(p)),H(\condmem{t}{p})^2\Rightarrow H(\condmem{\suc(t)}{p})^4}{
      H(\sInv_v(p)),H(\condmem{t}{p})^2\Rightarrow H^2((\condmem{\suc(t)}{p})^2)
      &
      \infer[\text{Prop.~\ref{prop:square}}]{H^2((\condmem{\suc(t)}{p})^2)\Rightarrow H(\condmem{\suc(t)}{p})^4}{}
    }
    \qedhere
  \]
\end{proof}

\subsection{Constructing \texorpdfstring{$p^+$}{p+} (Condition~\ref{cond:shift})}

To derive $H(\sInv_v(p))\Rightarrow \sCl(p^+)$, it suffices to show that
\[
  H(\sInv_v(p)),\condmem{u}{p^+}\Rightarrow (\condmem{\suc(u)}{p^+})^2
\]
is derivable for a fresh variable $u$.

\begin{samepage}
Compare this goal with the conclusion of Lemma~\ref{lem:inv-transfer}.
Taking $t=\suc(u)$ and grouping the four copies on the right into pairs
reveals the following correspondence.
\[
  H(\sInv_v(p)),\;
  \underbrace{H(\condmem{\suc(u)}{p})^2}_{\text{corresponds to }\condmem{u}{p^+}}
  \Rightarrow
  \Bigl(\underbrace{H(\condmem{\suc^2(u)}{p})^2}_{\text{corresponds to }\condmem{\suc(u)}{p^+}}\Bigr)^2
\]
Replacing $u$ by $\suc(u)$ in the formula above the left brace
gives the formula above the right brace.
We therefore use the former as the defining condition for $u\in p^+$.
\end{samepage}

\begin{definition}\label{def:p-plus}
  Given a term $p$, choose a variable $u$ that does not occur free in $p$ and put
  \[
    p^+ := \{u\mid H(\condmem{\suc(u)}{p})^2\}.
  \]
\end{definition}

Here we first apply $H$ to $\condmem{\suc(u)}{p}$ and then square the result.
The rules for membership make $H(\condmem{\suc(t)}{p})^2$ and $t\in p^+$ interderivable.
To establish the correspondence above, we must also derive $H(t\in t)$,
the right conjunct of $\condmem{t}{p^+}$, from the same assumption.
For this we use~\eqref{eq:suc-self}, which relates the self-membership of
$\suc(t)$ to that of $t$.

\begin{lemma}\label{lem:inv-plus}
  For all terms $p,t$, both of the following sequents are derivable.
  \[
    \condmem{t}{p^+}\Rightarrow H(\condmem{\suc(t)}{p})^2,
    \qquad
    H(\condmem{\suc(t)}{p})^2\Rightarrow \condmem{t}{p^+}.
  \]
\end{lemma}
\begin{proof}
  The first sequent follows from the left conjunct $t\in p^+$ of $\condmem{t}{p^+}$.
  For the second, it remains to derive the right conjunct $H(t\in t)$.
  Taking $\Gamma$ to be the empty sequence in~\eqref{eq:lift-H} allows us
  to infer $H(A)\Rightarrow H(B)$ from $A\Rightarrow B$.
  We call this inference the \emph{monotonicity of $H$}.

  We apply monotonicity to the derivation that extracts the right conjunct of $\condmem{\suc(t)}{p}$.
  \[
    \infer[\eqref{eq:lift-H}]{H(\condmem{\suc(t)}{p})\Rightarrow H^2(\suc(t)\in\suc(t))}{
      \condmem{\suc(t)}{p}\Rightarrow H(\suc(t)\in\suc(t))
    }
  \]
  Applying monotonicity twice to the left-hand sequent in~\eqref{eq:suc-self}
  gives $H^3((t\in t)^2)$ on the right. We then use Proposition~\ref{prop:square}
  with $m=3$ and $n=1$.
  \[
    \infer[\mathrm{cut}]{H^2(\suc(t)\in\suc(t))\Rightarrow H(t\in t)}{
      H^2(\suc(t)\in\suc(t))\Rightarrow H^3((t\in t)^2)
      &
      \infer[\text{Prop.~\ref{prop:square}}]{H^3((t\in t)^2)\Rightarrow H(t\in t)}{}
    }
  \]
  Thus one of the two factors in $H(\condmem{\suc(t)}{p})^2$ suffices to derive $H(t\in t)$.
  \[
    \infer[\wedge\mathrm{R}]{H(\condmem{\suc(t)}{p})^2\Rightarrow \condmem{t}{p^+}}{
      H(\condmem{\suc(t)}{p})^2\Rightarrow t\in p^+
      &
      H(\condmem{\suc(t)}{p})^2\Rightarrow H(t\in t)
    }
    \qedhere
  \]
\end{proof}

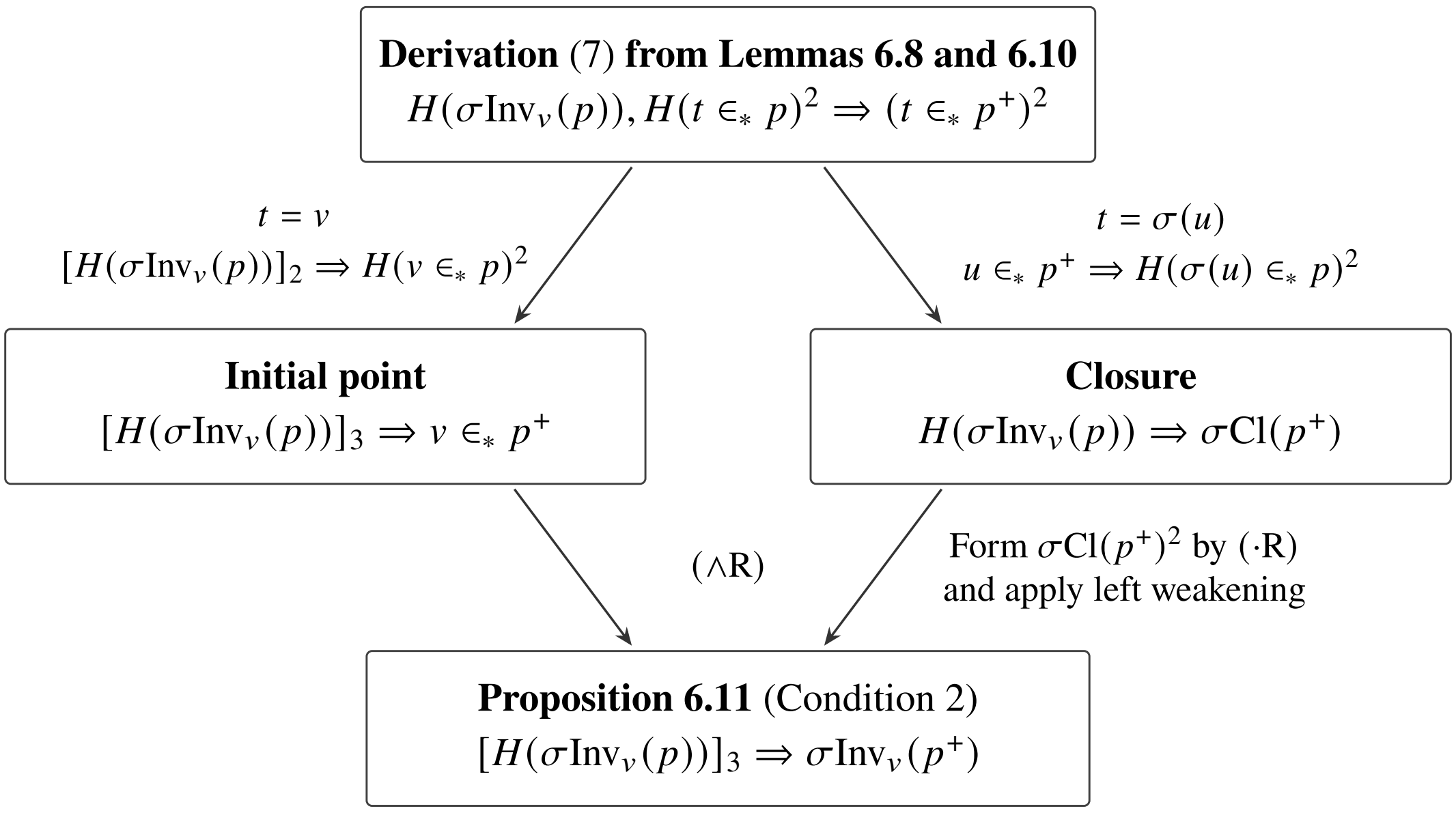
\begin{figure}[!htbp]
  \centering
  \begin{tikzpicture}[proof diagram]
    \node[statement] (common)
      {\textbf{Derivation~\eqref{eq:inv-common} from Lemmas~\ref{lem:inv-transfer} and~\ref{lem:inv-plus}}\\[2pt]
       $H(\sInv_v(p)),H(\condmem{t}{p})^2\Rightarrow (\condmem{t}{p^+})^2$};
    \node[branch, below=16mm of common, xshift=-39mm, minimum width=62mm] (start)
      {\textbf{Initial point}\\[2pt]
       $\mult{H(\sInv_v(p))}{3}\Rightarrow \condmem{v}{p^+}$};
    \node[branch, below=16mm of common, xshift=39mm, minimum width=62mm] (closed)
      {\textbf{Closure}\\[2pt]
       $H(\sInv_v(p))\Rightarrow \sCl(p^+)$};
    \draw[proof arrow] ([xshift=-9mm]common.south) -- ([xshift=18mm]start.north);
    \draw[proof arrow] ([xshift=9mm]common.south) -- ([xshift=-18mm]closed.north);
    \node[reason] at ([xshift=-3mm,yshift=8mm]start.north)
      {$t=v$\\[2pt] $\mult{H(\sInv_v(p))}{2}\Rightarrow H(\condmem{v}{p})^2$};
    \node[reason] at ([xshift=3mm,yshift=8mm]closed.north)
      {$t=\suc(u)$\\[2pt] $\condmem{u}{p^+}\Rightarrow H(\condmem{\suc(u)}{p})^2$};

    \node[statement, below=16mm of start, xshift=39mm] (result)
      {\textbf{Proposition~\ref{prop:inv-shift}} (Condition~\ref{cond:shift})\\[2pt]
       $\mult{H(\sInv_v(p))}{3}\Rightarrow \sInv_v(p^+)$};
    \draw[proof arrow] ([xshift=18mm]start.south) -- ([xshift=-9mm]result.north);
    \draw[proof arrow] ([xshift=-18mm]closed.south) --
      node[reason, right=5mm] {Form $\sCl(p^+)^2$ by $(\cdot\mathrm{R})$\\
        and apply left weakening} ([xshift=9mm]result.north);
    \node[reason] at ([yshift=8mm]result.north) {$(\wedge\mathrm{R})$};
  \end{tikzpicture}
  \caption{Two substitutions yielding the initial condition and closure}
  \label{fig:inv-shift}
\end{figure}

\paragraph{A common derivation for the initial point and closure.}
We square both sides of the second sequent in Lemma~\ref{lem:inv-plus}
and cut the resulting sequent against the conclusion of Lemma~\ref{lem:inv-transfer}.
\begin{equation}\label{eq:inv-common}
  \infer[\mathrm{cut}]{H(\sInv_v(p)),H(\condmem{t}{p})^2\Rightarrow (\condmem{t}{p^+})^2}{
    H(\sInv_v(p)),H(\condmem{t}{p})^2\Rightarrow H(\condmem{\suc(t)}{p})^4
    &
    H(\condmem{\suc(t)}{p})^4\Rightarrow (\condmem{t}{p^+})^2
  }
\end{equation}
As Figure~\ref{fig:inv-shift} shows, the proof branches at~\eqref{eq:inv-common}.
Taking $t=v$ gives the initial condition, and taking $t=\suc(u)$ gives closure.
The two branches differ in how we derive $H(\condmem{t}{p})^2$ on the left.

\begin{proposition}[Condition~\ref{cond:shift}]\label{prop:inv-shift}
  For all terms $v,p$, the sequent $\mult{H(\sInv_v(p))}{3}\Rightarrow \sInv_v(p^+)$ is derivable.
\end{proposition}
\begin{proof}
  \emph{Initial point.} Take $t=v$ in~\eqref{eq:inv-common}.
  Applying the monotonicity of $H$ to $\sInv_v(p)\Rightarrow \condmem{v}{p}$ gives
  $H(\sInv_v(p))\Rightarrow H(\condmem{v}{p})$.
  We use this derivation twice to obtain the formula $H(\condmem{v}{p})^2$
  on the left of~\eqref{eq:inv-common}.
  \[
    \infer[\mathrm{cut}]{\mult{H(\sInv_v(p))}{3}\Rightarrow (\condmem{v}{p^+})^2}{
      \mult{H(\sInv_v(p))}{2}\Rightarrow H(\condmem{v}{p})^2
      &
      \infer[\eqref{eq:inv-common}]{H(\condmem{v}{p})^2,H(\sInv_v(p))\Rightarrow (\condmem{v}{p^+})^2}{}
    }
  \]
  Retaining one of the two factors on the right yields
  $\mult{H(\sInv_v(p))}{3}\Rightarrow \condmem{v}{p^+}$.

  \emph{Closure.} Choose a fresh variable $u$ that occurs free in neither $v$ nor $p$.
  Take $t=\suc(u)$ in~\eqref{eq:inv-common}.
  With this choice, the proof of Lemma~\ref{lem:inv-transfer} uses $(\forall\mathrm{L})$
  to instantiate $\sCl(p)$ at $\suc(u)$ in~\eqref{eq:inv-step}.
  Since $\suc(u)$ is an abstraction term in which $u$ occurs free,
  this application of the left rule for universal quantification is also forbidden in $\Lset^{-}$.

  By the first sequent of Lemma~\ref{lem:inv-plus}, we can derive
  $H(\condmem{\suc(u)}{p})^2$ from $\condmem{u}{p^+}$.
  \[
    \infer[\forall\mathrm{R}]{H(\sInv_v(p))\Rightarrow \sCl(p^+)}{
      \infer[\mathord{\to}\mathrm{R}]{H(\sInv_v(p))\Rightarrow \condmem{u}{p^+}\to (\condmem{\suc(u)}{p^+})^2}{
        \infer[\mathrm{cut}]{\condmem{u}{p^+},H(\sInv_v(p))\Rightarrow (\condmem{\suc(u)}{p^+})^2}{
          \condmem{u}{p^+}\Rightarrow H(\condmem{\suc(u)}{p})^2
          &
          H(\condmem{\suc(u)}{p})^2,H(\sInv_v(p))\Rightarrow (\condmem{\suc(u)}{p^+})^2
        }
      }
    }
  \]

  \begin{samepage}
  \emph{Combining the initial condition and closure.}
  We have used three copies of $H(\sInv_v(p))$ for the initial condition and one for closure.
  We use the derivation of closure twice to obtain $\sCl(p^+)^2$
  and apply left weakening to increase the number of assumptions from two to three.
  Finally, $(\wedge\mathrm{R})$ yields the desired sequent.
  \[
    \infer[\wedge\mathrm{R}]{\mult{H(\sInv_v(p))}{3}\Rightarrow \sInv_v(p^+)}{
      \mult{H(\sInv_v(p))}{3}\Rightarrow \condmem{v}{p^+}
      &
      \infer[\mathrm{WL}]{\mult{H(\sInv_v(p))}{3}\Rightarrow \sCl(p^+)^2}{
        \infer[\cdot\mathrm{R}]{\mult{H(\sInv_v(p))}{2}\Rightarrow \sCl(p^+)^2}{
          H(\sInv_v(p))\Rightarrow \sCl(p^+)
          &
          H(\sInv_v(p))\Rightarrow \sCl(p^+)
        }
      }
    }
    \qedhere
  \]
  \end{samepage}
\end{proof}

\begin{samepage}
\subsection{Verification of the three conditions and diagonalization}

\begin{theorem}\label{thm:contradiction}
  $\MTLset$ is inconsistent.
\end{theorem}
\begin{proof}
  For $\sInv_v(p)$ as in Definition~\ref{def:sinv}, take $p^+$ from Definition~\ref{def:p-plus}
  and the fourfold self-membership set $\quadr$ from Definition~\ref{def:quadr}.
  For arbitrary terms $v,p$, the following sequents establish
  the three conditions used in Figure~\ref{fig:diagonal}.
  \[
    \begin{aligned}
      \text{Condition~\ref{cond:report}} && \sInv_v(p) &\Rightarrow H(v\in v) && \text{(Proposition~\ref{prop:inv-report})}\\
      \text{Condition~\ref{cond:shift}} && \mult{H(\sInv_v(p))}{3} &\Rightarrow \sInv_v(p^+) && \text{(Proposition~\ref{prop:inv-shift})}\\
      \text{Condition~\ref{cond:build}} && \mult{v\in v}{4} &\Rightarrow \sInv_v(\quadr) && \text{(Proposition~\ref{prop:inv-build})}
    \end{aligned}
  \]
  Theorem~\ref{thm:diagonal} now gives $\Rightarrow 0$.
\end{proof}
\end{samepage}

\end{document}